\documentclass[preprint,11pt,a4paper]{elsarticle}
\usepackage{mathrsfs}
\usepackage{amsmath,amssymb,latexsym,amsfonts,amsthm}
\usepackage[a4paper,margin=2.5cm]{geometry}
\usepackage[hidelinks]{hyperref}
\hypersetup{pdftitle={Discrete Approximation of Reflected Diffusion Processes},
  pdfauthor={Zhen-Qing Chen and Xiaodan Li}}
\journal{Stochastic Processes and their Applications}
\numberwithin{equation}{section}
\allowdisplaybreaks

\newcounter{assumption}
\newcommand{\assmark}[1]{\leavevmode\renewcommand{\theassumption}{#1}\refstepcounter{assumption}}
\newcommand{\assitem}[1]{\item[(#1)]\assmark{#1}}
\DeclareRobustCommand{\assref}[1]{\hyperref[ass:#1]{\textup{(\ref*{ass:#1})}}}

\def\sX{\mathcal X}

\newcommand{\bN}{{\mathbb N}}
\newcommand{\bQ}{{\mathbb Q}}
\newcommand{\bP}{{\mathbb P}}
\newcommand{\bE}{{\mathbb E}}
\newcommand{\bR}{{\mathbb R}}
\newcommand{\bZ}{{\mathbb Z}}
\newcommand{\bD}{{\mathbb D}}
\newcommand{\sE}{{\mathcal E}}
\newcommand{\sG}{{\mathcal G}}

\newcommand{\sP}{{\mathcal P}}
\newcommand{\sA}{{\mathcal A}}
\newcommand{\ol}[1]{\overline{#1}}
\newcommand{\wt}[1]{\widetilde{#1}}
\newcommand{\dist}{\operatorname{dist}}
\newcommand{\card}{\operatorname{card}}
\newcommand{\sgn}{\operatorname{sgn}}
\newcommand{\lto}{\rightharpoonup}

\newtheorem{thm}{Theorem}[section]
\newtheoremstyle{namedlemma}{\topsep}{\topsep}{\itshape}{}{\bfseries}{.}{.5em}
  {\thmname{#1}\thmnumber{ #2}\thmnote{. #3}}
\theoremstyle{namedlemma}
\newtheorem{lem}{Lemma}[section]
\theoremstyle{plain}
\newtheorem{prop}[lem]{Proposition}
\newtheorem{cor}[lem]{Corollary}
\theoremstyle{remark}
\newtheorem{rem}[lem]{Remark}

\begin{document}

\begin{frontmatter}

\title{Discrete Approximation of Reflected Diffusion Processes}

\author[uw]{Zhen-Qing Chen}
\ead{zqchen@uw.edu}
\author[shufe]{Xiaodan Li}
\ead{lixiaodan@mail.shufe.edu.cn}

\address[uw]{Department of Mathematics, University of Washington, Seattle, WA 98195, USA}
\address[shufe]{School of Mathematics, Shanghai University of Finance and Economics, Shanghai 200433, China}

\begin{abstract}
We study the discrete approximation of symmetric reflected diffusions, as well as of symmetric reflected diffusions with jumps, on bounded domains by continuous time Markov chains on grids. This has two aspects: for simulation the Markov chains should be as simple as possible, while for a weak convergence theory they should be as general as possible. Let $D\subset\mathbb R^d$ be a bounded domain and $A$ a continuous, symmetric, uniformly elliptic matrix-valued function on $D$. For general symmetric Markov chains on grids inside $D$, possibly of unbounded range, we give conditions on the conductances under which the chains, started from the symmetrizing measure, converge weakly to the reflected diffusion associated with the Dirichlet form $\int_D\nabla f\cdot A\nabla g\,dx$ on $W^{1,2}(D)$. On arbitrary bounded domains, short jumps are required to follow lattice paths inside the grid. The same holds for reflected diffusions with jumps. For simulation, we construct for every such $A$ Markov chains of finite range satisfying these conditions and study the smallest possible range: nearest neighbor Markov chains suffice exactly when $A$ is diagonal, and in the worst case the range grows linearly in the ellipticity constant of $A$. Similar constructions are given for two classes of jump kernels. The limit is identified through convergence of resolvents, which requires only a linear comparison of the discrete and continuous Dirichlet forms and no heat kernel estimates. The results in particular extend those of Burdzy and Chen for reflected Brownian motion.
\end{abstract}


\end{frontmatter}

\section{Introduction}\label{Section 1}

\subsection{Reflected diffusions and their approximation}\label{sub:aspects}
Let $D\subset\bR^d$ be a bounded domain and let $A=(a_{ij})$ be a continuous, symmetric and uniformly elliptic matrix-valued function on $D$. The bilinear form
$$\sE(f,g)=\int_D\nabla f(x)\cdot A(x)\nabla g(x)\,dx,\qquad f,g\in W^{1,2}(D),$$
is a Dirichlet form on $L^2(D,dx)$, and the symmetric Markov process associated with it is called the \emph{symmetric reflected diffusion} on $\ol D$ with diffusion matrix $A$. When $\partial D$ and $A$ are smooth, this is the classical diffusion with generator $\nabla\cdot(A\nabla)$ in $D$ and conormal reflection at $\partial D$, which can be constructed by solving a stochastic differential equation with reflection \cite{lions1984stochastic,saisho1987stochastic,tanaka2002stochastic}. For rough domains no such pathwise construction is available, and the process is defined through its Dirichlet form only. On a completely general bounded domain, the form need not even be regular on $\ol D$. The process is then first constructed on an abstract compactification of $D$ \cite{Fu67} and afterwards projected to $\ol D$ \cite{C93}.

Reflected diffusions are basic objects in both probability and analysis. They are the processes associated with elliptic and parabolic equations with Neumann, or more generally conormal, boundary conditions. Their transition semigroups solve the corresponding heat equation with zero flux across the boundary, and they give probabilistic representations of solutions of the Neumann problem \cite{BH91,Hsu85}. They are also a natural tool for studying how the geometry of a domain influences the Neumann heat kernel and the Neumann eigenfunctions \cite{AB04,BB99}. In applications, reflected processes model quantities that are confined to a region, such as particles diffusing in a container with an insulating wall, constrained population or inventory levels, and heavy traffic limits of queueing networks \cite{HR81,Rei84}. Reflected processes with jumps arise in the same way when the underlying dynamics are non-local \cite{BBC03,CK03}. Explicit formulas are rarely available for these models, especially when the coefficients vary or the boundary is rough. Discrete approximations are therefore important in two ways. They are the basis of numerical simulation \cite{BGT04,KD01,Slo94}, and they show that the reflected process is the universal scaling limit of a large class of random walks that are simply confined to the domain.

Despite this, little is known about such approximations beyond the case of reflected Brownian motion. The numerical schemes mentioned above are based on stochastic differential equations with reflection, and so require regularity of the boundary and of the coefficients. On non-smooth domains, the only results we are aware of are those of \cite{BC08,BC13} for reflected Brownian motion and simple random walks. To the best of our knowledge, the approximation of symmetric reflected diffusions with variable coefficients on general bounded domains by Markov chains on grids has not been studied before, and neither has the approximation of reflected diffusions with jumps. These are the topics of this paper.

It is natural to ask whether such a process, defined in a rather abstract way, can be obtained as the scaling limit of Markov chains on fine grids inside $D$. A positive answer gives a concrete probabilistic picture of the symmetric reflected diffusion: the Markov chain simply does not jump out of the domain, and no boundary condition has to be imposed by hand.

Discrete approximation has two aspects, and they make opposite demands on the Markov chains. The first aspect is simulation. To simulate a reflected diffusion, or a reflected diffusion with jumps, the approximating scheme should be as simple as possible. In particular, each step of the Markov chain should be easy to describe and of finite range. Such schemes are useful in practice, especially on domains whose boundary is too irregular for other methods. The second aspect is the convergence theory. Here the aim is to decide whether a given sequence of Markov chains converges weakly and to identify its weak limit. For this purpose the class of Markov chains should be as general as possible, so that the results also apply to chains that were not designed with a particular limit in mind.

This paper addresses both aspects. Our main theorems are convergence criteria for general symmetric Markov chains on grids, possibly of unbounded range, on arbitrary bounded domains, and with limits that may have jumps. For simulation, we construct finite-range conductances for the diffusion part and show how to add a non-local part for two classes of jump kernels. On the methodological side, our proofs require no boundary regularity and no uniform heat kernel estimates. Tightness is established uniformly for limits with or without jumps by refining the Lyons--Zheng decomposition via Skorokhod modulus estimates, and the limit is identified through strong convergence of resolvents on varying Hilbert spaces (and hence Mosco convergence) derived from a purely linear local comparison of the discrete and continuous Dirichlet forms.

\subsection{Background}
For processes on the whole space $\bR^d$, the approximation of diffusions by Markov chains is a classical subject. Stroock and Varadhan \cite{stroock2007multidimensional} treated generators in non-divergence form by means of the martingale problem. For generators in divergence form with non-smooth coefficients, where the martingale problem is not a convenient tool, Stroock and Zheng \cite{stroock1997markov} proved convergence of symmetric Markov chains with bounded range, using a discrete version of the De Giorgi--Moser--Nash theory. Bass and Kumagai \cite{bass2008symmetric} extended this to Markov chains with unbounded range under a second moment condition on the conductances. Bass, Kumagai and Uemura \cite{BKU} allowed limits having both a diffusive and a jump part. Chen, Kim and Kumagai \cite{chen2013discrete} treated pure jump processes on metric measure spaces. A common feature of these works is that a priori heat kernel estimates for the Markov chains, uniform in the mesh size, are used both to prove tightness and to identify the limit.

For reflected processes on bounded domains such estimates are not available unless the boundary is fairly regular, and a different approach is needed. Burdzy and Chen \cite{BC08} showed that reflected Brownian motion on a bounded domain $D$ satisfying a mild condition (condition \assref{A1} below) is the limit of simple random walks on the grids $D_n\subset n^{-1}\bZ^d\cap D$. Their key observation was that tightness can be obtained from the forward--backward martingale decomposition of Lyons and Zheng \cite{lyons1988crossing}, which needs nothing more than the symmetry of the walk and a bound on the second moment of its jumps. In \cite{BC13} they removed the condition on the domain altogether, by constructing a dense family of test functions in $W^{1,2}(D)$ that is adapted to the grids.

\subsection{Main results}
We extend the results of \cite{BC08,BC13} in two directions: from Brownian motion to reflected diffusions with continuous, possibly non-diagonal, variable coefficients, and from diffusions to reflected processes with jumps. At the same time, the simple random walk is replaced by general symmetric Markov chains, possibly of unbounded range, in the spirit of \cite{bass2008symmetric}.

Let us describe the setting informally; precise definitions are given in \S\ref{Section 2}. For each $n$, the grid $D_n\subset n^{-1}\bZ^d\cap D$ of \cite{BC08} is constructed as follows. Fix a reference point $x_0\in D$ and a constant $c_*\in(0,1)$. Consider the closed cubes of side length $1/n$ with vertices in $n^{-1}\bZ^d$ which lie in $D$ at distance more than $c_*/n$ from $\partial D$.
Let $D_n$ be the set of vertices of those cubes that can be reached from a cube containing $x_0$ through a chain of such cubes, consecutive ones sharing a $(d-1)$-dimensional face. 

Let $X^n$ be the continuous time symmetric Markov chain on $D_n$ with conductances $C^n_{x,y}$, that is, the chain whose Dirichlet form is
$$\sE^n(f,g)=n^{2-d}\sum_{x,y\in D_n}\big(f(x)-f(y)\big)\big(g(x)-g(y)\big)C^n_{x,y}$$
on $L^2(D_n,m_n)$, where $m_n$ is, up to a boundary correction, $n^{-d}$ times the counting measure on $D_n$. The conductances 
$\{C^n_{x,y}: x, y\in D_n\}$ 
are assumed to satisfy a uniform local irreducibility condition \assref{B1}. To describe their contribution to diffusion, we distribute each jump over the edges of a prescribed lattice path between its endpoints. This gives an \emph{effective diffusion matrix} $A^{(n)}$. In both results below, convergence is weak convergence on $\bD([0,\infty),\ol D)$ with initial measures $m_n$ for the chains and Lebesgue measure $m$ for the limit.
\begin{itemize}
\item[(i)] \emph{Reflected diffusions (Theorem \ref{thm2.1}).}
Assume that the conductances satisfy the domination condition \assref{B2} and that $A^{(n)}$ converges to $A$ locally uniformly in $D$ \assref{C1}. Then $X^n$ converges to the reflected diffusion with matrix $A$ under either of two conditions. We may assume the density property \assref{A1} of the domain, or we may require the canonical paths of short jumps to stay in the grid \assref{B3}. Both alternatives allow unbounded range in lattice units.
\item[(ii)] \emph{Reflected diffusions with jumps (Theorem \ref{thm:jumps}).}
Assume \assref{B3} and split the conductances into a local part satisfying \assref{B2} and a jump part. Under \assref{C2}, the local matrices converge to $A$ and the rescaled jump kernels converge to $j$ off the diagonal. Then $X^n$ converges to the reflected process with form
\[
 \sE(f,g)+\iint_{D\times D}(f(x)-f(y))(g(x)-g(y))j(x,y)\,dx\,dy
\]
on $W^{1,2}(D)$. These assumptions also imply that the jump energy is bounded by the squared Sobolev norm, so that this form is defined on all of $W^{1,2}(D)$.
\end{itemize}
These theorems are convergence criteria: they apply to any family of conductances satisfying the stated conditions, and thus address the second aspect described in \S\ref{sub:aspects}. The first aspect is addressed in \S\ref{sec:construction}. For every continuous uniformly elliptic $A$ we construct conductances of finite range satisfying \assref{B1}--\assref{B5} and \assref{C1} (Proposition \ref{prop:construct-diffusion}). The construction rests on a decomposition $A(x)=\sum_{v\in V}\alpha_v(x)\,vv^{\mathsf T}$ of $A$ along finitely many lattice directions with nonnegative continuous coefficients. For a prescribed range, Proposition \ref{prop:minrange} gives a necessary condition and a slightly stronger sufficient condition. Under \assref{C1}, nearest neighbor chains suffice exactly when $A$ is diagonal. Moreover, jumps of length at most $\sqrt2/n$ suffice when $A$ is uniformly strictly diagonally dominant. For general $A$ satisfying \eqref{eq:ue}, jumps of length at most $\sqrt d\,(\lambda_0+1)/n$ suffice. For fixed $d\ge2$, the worst-case range in lattice units grows linearly in $\lambda_0$ (Corollary \ref{cor:worst-range}). Finally, we construct conductances satisfying the hypotheses of Theorem \ref{thm:jumps} for bounded jump kernels vanishing near the diagonal on arbitrary bounded domains, and for kernels of stable type on rectangular boxes (Proposition \ref{prop:construct-jumps}).

In all of the theorems above, the Markov chains are started from their symmetrizing measure $m_n$. This is the price we pay for working on general bounded domains without boundary regularity or uniform heat kernel estimates: convergence from a fixed starting point would require regularity of the limiting semigroup up to the boundary, which is not available in this generality.

\subsection{A heuristic derivation}\label{sub:heur}
To see how the effective diffusion matrix arises, consider first jumps of length at most $R/n$ in the interior of $D$. Let $u_n$ be a function on $D_n$ and $g$ a smooth test function. For $g(x)=x_j$, the contribution of an ordered pair $(x,y)$ to $\sE^n(u_n,g|_{D_n})$ is
\[
 n^{2-d}C^n_{x,y}\big(u_n(y)-u_n(x)\big)(y-x)_j .
\]
Write $u_n(y)-u_n(x)$ as a sum of signed increments along the lattice path that changes the coordinates of $x$ successively to those of $y$. Each time this path traverses the edge from $z$ to $z+e_i/n$, the coefficient of $u_n(z+e_i/n)-u_n(z)$ receives a contribution of
\[
 n^{2-d}C^n_{x,y}(y-x)_j\,\sgn((y-x)_i).
\]
Summing over the paths through this edge gives $n^{1-d}a^{(n)}_{ij}(z)$, by the definition of $A^{(n)}$ in \eqref{eq4.1}. Thus the edge increment enters the form through the forward difference $D_i^nu_n(z)=n(u_n(z+e_i/n)-u_n(z))$, with weight $n^{-d}a^{(n)}_{ij}(z)$.

For a general $g$, we use the linear approximation $\nabla g(z)\cdot(y-x)$ at each edge of the path. To keep the calculation away from the boundary, we weight the starting point $x$ by a continuous function $\chi$ with compact support in $D$. The resulting comparison is
\[
 n^{2-d}\sum_{x,y\in D_n}\chi(x)\big(u_n(y)-u_n(x)\big)
 \big(g(y)-g(x)\big)C^n_{x,y}
 \ \approx\ \int_D D^nu_n\cdot A^{(n)}(\chi\nabla g)\,dx ,
\]
where $D^nu_n$ is extended as a constant on each grid cell. Here $\approx$ means that the difference tends to zero for sequences with bounded grid edge energy, as proved in Proposition \ref{prop:key}. The advantage is that weak convergence of the forward differences suffices on the right, since \assref{C1} gives uniform convergence of the matrices on the support of $\chi$.

\subsection{Outline of the proofs and novelties}
As usual, the proof of weak convergence has two parts: tightness of the laws of $X^n$, and identification of the limit points.

\emph{Tightness.} As in \cite{BC08}, we use the Lyons--Zheng decomposition \cite{lyons1988crossing}. The difficulty for limits with jumps is that the sum of two tight sequences need not be tight in the Skorokhod $J_1$ topology. Write $f(X^n_t)-f(X^n_0)=M_t^n+B_t^n$, where $M^n$ is the martingale in Dynkin's formula and $B^n$ is continuous. A second moment bound gives tightness of $M^n$. Reversibility gives the same bound for the martingale computed along the reversed path. The key observation is that we can control the oscillation of $B^n$ by superimposing a time partition for the forward martingale and the reflection of a partition for the backward martingale. Continuity of $B^n$ allows us to join the estimates across partition points (Lemma \ref{lem:sum}). This gives C-tightness of $B^n$ and hence tightness of $f(X^n)$, whether or not the limit has jumps (Theorem \ref{thm3.1}).

\emph{Identification of the limit.} This is the main difficulty. In \cite{bass2008symmetric,BKU} the limit is identified with the help of heat kernel estimates, which provide equicontinuity of the semigroups of the Markov chains. No such estimates are known for reflected processes on general domains. In fact, the limit process need not even be a strong Markov process on $\ol D$. The argument of \cite{BC08,BC13}, on the other hand, uses special features of the simple random walk and of the Laplacian. We proceed through the resolvents $G^n_\lambda$ of the Markov chains. The heuristic computation above suggests that, for $f\in C(\ol D)$ and for $g$ in a suitable class of test functions,
$$\lim_{n\to\infty}\sE^n(G^n_\lambda (f|_{D_n}),g|_{D_n})=\sE(u,g)$$
whenever $u$ is a weak limit of the functions $G^n_\lambda (f|_{D_n})$. Proposition \ref{prop:scheme} shows that this property, together with tightness, already implies the weak convergence of the Markov chains. Indeed, it first identifies $u$ as the resolvent $G_\lambda f$ of the limiting form. To pass from weak to strong convergence, we use the resolvent identity at $\lambda$ and $\lambda+h$. It expresses the inner product of the two discrete resolvents applied to the same function as a difference quotient. For fixed $h>0$ weak convergence determines its limit, and letting $h\downarrow0$ gives convergence of the norms. This yields strong convergence on varying Hilbert spaces in the sense of \cite{kuwae2003convergence}. By the Kuwae--Shioya theorem, strong convergence of the resolvents implies strong convergence of the semigroups. Applying this convergence successively in the semigroup formula for the finite-dimensional distributions gives their convergence at all fixed times. For the limit process we use only \eqref{eq:fdd}, which holds even when the projection onto $\ol D$ fails to be strong Markov. We emphasize that the hypothesis is linear in the unknown function $G^n_\lambda (f|_{D_n})$, and that no regularity of the limiting semigroup is required. In particular, we never verify the two conditions in the definition of Mosco convergence directly. By the results of \cite{kuwae2003convergence}, strong convergence of the resolvents is equivalent to Mosco convergence of the Dirichlet forms, so Mosco convergence is obtained as a consequence (Remark \ref{rem:mosco}). The proposition is formulated for a general Dirichlet form with domain $W^{1,2}(D)$ and a general dense class of test functions, and is used in the proof of both theorems. To verify this mixed-form convergence, we first truncate long jumps using \assref{B2} (Lemma \ref{lem:truncate}) and apply the interior comparison of Proposition \ref{prop:key} (based on the path decomposition of \cite[Lemma 6.3]{bass2008symmetric}). Near $\partial D$, the boundary contribution is controlled directly for $g\in C_b^1(\ol D)$ under \assref{A1}, and via adapted smooth test functions in the spirit of \cite{BC13} together with \assref{B3} on general domains; for limits with jumps, the same comparison is applied to the local part and the jump kernel is treated separately.

\subsection{Organization of the paper}
In \S\ref{Section 2} we introduce the grids, the Markov chains, the conditions on the conductances and the effective diffusion matrix, and we state the main theorems. Tightness is established in \S\ref{Section 3}. 
\S\ref{Section 4} contains the analytic core of the paper: the comparison of functions on $D_n$ and on $D$, the comparison of the Dirichlet forms (Proposition \ref{prop:key}) and the passage from resolvents to processes (Proposition \ref{prop:scheme}). \S\ref{Section 5} gives the common truncation argument and proves Theorem \ref{thm2.1} under \assref{A1}. \S\ref{Section 6} treats the alternative \assref{B3} and provides the boundary estimate used in \S\ref{Section 7} to prove Theorem \ref{thm:jumps}. Finally, in \S\ref{sec:construction} we construct conductances satisfying the hypotheses of these theorems.

\subsection*{Notation} For $a,b\in\bR$, $a\vee b:=\max\{a,b\}$ and $a\wedge b:=\min\{a,b\}$. We write $\bN:=\{1,2,\dots\}$, and $\sgn t$ is $1$, $0$ or $-1$ according as $t>0$, $t=0$ or $t<0$. 
For $D\subset\bR^d$, $C_b(D)$, $C_c(D)$, $C^1(D)$ and $C^\infty(D)$ denote respectively the bounded continuous functions, the compactly supported continuous functions, the continuously differentiable functions and the smooth functions on $D$. A subscript $c$ indicates compact support, as in $C_c^\infty(D)$. For a closed set $\ol D$ we let $C(\ol D)$ be the continuous functions on $\ol D$ and
$$
C^1_b (\ol D):=\{g|_{\ol D}:\ g\in C^1(\bR^d),\ g,\nabla g\ \text{bounded}\}.
$$
Thus for $g\in C^1_b (\ol D)$ we have $|g(x)-g(y)|\le \|\nabla g\|_\infty |x-y|$ for all $x,y\in\ol D$ (not only when the segment $\ol{xy}$ lies in $D$), where $\|\nabla g\|_\infty$ is the supremum of $|\nabla g|$ over $\bR^d$. By the Stone--Weierstrass theorem $C^1_b (\ol D)$ is dense in $C(\ol D)$ with respect to the uniform norm.  We denote by $B(x,r)$ the open Euclidean ball of radius $r$ centered at $x$, and by $\operatorname{diam}D$ the diameter of $D$. For sets $U,U'\subset\bR^d$, $\dist(x,U):=\inf_{y\in U}|x-y|$ and $\dist(U,U'):=\inf_{x\in U}\dist(x,U')$, and the closed $r$-neighborhood of $U$ is $\{x:\dist(x,U)\le r\}$. The indicator function of a set $U$ is $\mathbf 1_{U}$. The support of a function $\chi$ is denoted by $\operatorname{supp}\chi$, and $\operatorname{conv}$ stands for the convex hull. The oscillation of a function $b$ on a set $I$ is $\sup_{s,t\in I}|b(t)-b(s)|$. For a $d\times d$ matrix $M$, $\operatorname{tr}M$ is its trace, $|M|$ is its Euclidean operator norm and for a matrix-valued function $\|M\|_\infty:=\sup_x|M(x)|$. For a c\`adl\`ag path $Y$, we write $Y_{t-}:=\lim_{s\uparrow t}Y_s$ and $\Delta Y_t:=Y_t-Y_{t-}$ for its jump at $t$. 
We write $\|\cdot\|_2$ for the $L^2(D,m)$-norm and $(\cdot,\cdot)$ for the $L^2(D,m)$ inner product; $\|\cdot\|_{2,n}$ and $(\cdot,\cdot)_n$ denote the norm and inner product of $L^2(D_n,m_n)$. We write $L^2(D)$ for $L^2(D,m)$. Weak convergence in $L^2(D)$ is denoted by $\lto$. Vectors in $\bR^d$ are regarded as column vectors. For a vector $v$, $v^{\mathsf T}$ denotes its transpose. Here $x\cdot y=x^{\mathsf T}y$ is the Euclidean inner product. For $x=(x_1,\dots,x_d)\in\bR^d$, $|x|$ is the Euclidean norm and $e_i$ is the $i$-th unit coordinate vector. 
We write $\card(U)$ for the cardinality of a set $U$. The letters $\sE$ and $\sG$ are reserved for the specific Dirichlet forms \eqref{eq1.1} and \eqref{equ2.4}, and $\sE^n$ for the discrete forms \eqref{eq2.2}; a generic symmetric form is denoted by $\mathcal Q$. For such a form on $L^2(D,m)$ we write $\mathcal Q_1(f,g):=\mathcal Q(f,g)+(f,g)$. The letters $c$ and $C$, with or without subscripts or primes, denote positive constants whose values are unimportant and which are independent of $n$; their dependence on other parameters is indicated when relevant. No confusion should arise with the conductances, which always carry the superscript $n$, as in $C^n_{x,y}$. In particular, $c_d$ denotes a positive constant depending only on $d$, whose value may change from line to line. $\bP_m$ and $\bE_m$ denote the law and the expectation of a Markov process with initial distribution $m$, and $\bP^n_{m_n}$, $\bE^n_{m_n}$ those of the Markov chain $X^n$ with initial distribution $m_n$. Note that $\bP_m$ is a finite measure of total mass $m(D)$, not necessarily a probability measure.

\section{Preliminaries and Main Results}\label{Section 2}

Let $D\subset \bR^d$ be a bounded domain (that is, a bounded connected open set), and let $m$ be the Lebesgue measure on $D$, extended to $\ol{D}$ by setting $m(\partial D)=0$. 
The reflected diffusion processes discussed in this paper are the symmetric Markov processes on $\ol{D}$ whose associated Dirichlet spaces are $(W^{1,2}(D),\sE)$ with symmetrizing measure $m$, where
\begin{align}\label{eq1.1}
\begin{split}
&W^{1,2}(D)=\{f\in L^2(D,m) :\nabla f\in L^2(D,m)\},\\
&\sE(f,g)=\int_D\nabla f\cdot A(x)\nabla g\, dx,\quad f,g\in W^{1,2}(D).
\end{split}
\end{align}
Here the gradient $\nabla f$ is understood in the sense of distributions. We refer to \cite{CF,FOT} for the theory of Dirichlet forms and the associated Markov processes; let us only recall the terminology used below. 
Let $\sX$ be a locally compact separable metric space and $\mu$ a Radon measure of full support on it. 
 A symmetric Dirichlet form $(\mathcal Q,\mathcal F)$ on $L^2(\sX,\mu)$ is said to be \emph{regular} if $\mathcal F\cap C_c(\sX)$ is dense in $\mathcal F$ with respect to the norm $\mathcal Q_1^{1/2}$ and dense in $C_c(\sX)$ with respect to the uniform norm. A subset of $\mathcal F$ with these two density properties is called a \emph{core}. A regular Dirichlet form $(\mathcal Q,\mathcal F)$ on $L^2(\sX,\mu)$ determines a $\mu$-symmetric \emph{Hunt process} on $\sX$, uniquely up to a $\mathcal Q$-polar set; see \cite{CF,FOT} for the notions of $\mathcal Q$-capacity and $\mathcal Q$-polar sets. A Hunt process is a strong Markov process with c\`adl\`ag paths which is quasi-left continuous. Here its transition semigroup is symmetric on $L^2(\sX,\mu)$. 
   The measure $\mu$ is called the \emph{symmetrizing measure}. Every $f\in\mathcal F$ admits a \emph{$\mathcal Q$-quasi-continuous} version, i.e.\ a version which is continuous outside open sets of arbitrarily small $\mathcal Q$-capacity, and $t\mapsto f(X_t)$ is then c\`adl\`ag along the paths of the process. The Hunt process associated with a strongly local regular Dirichlet form (one with $\mathcal Q(f,g)=0$ whenever $f$ is constant on a neighborhood of the support of $g$, such as \eqref{eq1.1}) is a \emph{diffusion}, i.e.\ it has continuous paths. Finally, the form $(\mathcal Q,\mathcal F)$ determines a strongly continuous contraction semigroup $(T_t)_{t\ge0}$ of symmetric operators on $L^2(\sX,\mu)$, the transition semigroup of the process, and its resolvent $G_\lambda:=\int_0^\infty e^{-\lambda t}T_tdt$, $\lambda>0$, is characterized by $G_\lambda f\in\mathcal F$ and $\mathcal Q(G_\lambda f,g)+\lambda(G_\lambda f,g)=(f,g)$ for all $g\in\mathcal F$. Throughout, $A(x)=\big(a_{ij}(x)\big)$ is a symmetric $d\times d$ matrix-valued function on $D$ such that
\begin{itemize}
\item[(a)] the map $x\mapsto A(x)$ is continuous on $D$;
\item[(b)] $A$ is uniformly elliptic and bounded: there is a constant $\lambda_0>0$ such that for every $x\in D$ and $\xi\in\bR^d$,
\begin{equation}\label{eq:ue}
\lambda_0^{-1}|\xi|^2\le\sum_{i,j=1}^da_{ij}(x)\xi_i\xi_j\le\lambda_0|\xi|^2.
\end{equation}
\end{itemize}
In particular $\sE_1(f,f):=\sE(f,f)+\|f\|_2^2$ is comparable to $\|f\|_{1,2}^2:=\|\nabla f\|_2^2+\|f\|_2^2$, the squared norm of the Sobolev space $W^{1,2}(D)$.

When $\partial D$ and $a_{ij}$ are smooth, the reflected diffusion process determined by \eqref{eq1.1} has been well studied from different points of view by many authors (e.g.\ \cite{ikeda2014stochastic,lions1984stochastic,saisho1987stochastic,tanaka2002stochastic}). We first consider the class of bounded non-smooth domains that satisfy the following condition. Examples of such domains are given in \cite{BC08}.

\assmark{A1}\label{ass:A1}(\theassumption) $C^1_b (\ol{D})$ is dense in $(W^{1,2}(D), \|\cdot\|_{1,2})$,\\
where $C^1_b (\ol D)$ is the class of restrictions of $C^1_b(\bR^d)$-functions defined in the Notation. Condition \assref{A1} holds, for example, for every $W^{1,2}$-extension domain, that is, a domain for which there is a bounded linear extension operator from $W^{1,2}(D)$ to $W^{1,2}(\bR^d)$. In particular, it holds for every bounded Lipschitz domain. Under \assref{A1} the Dirichlet form $(W^{1,2}(D),\sE)$ is regular on $L^2(\ol D,m)$ and therefore there is a symmetric diffusion $X$ taking values in $\ol{D}$ associated with it, called the reflected diffusion process on $D$. For a general bounded domain $D$, the Dirichlet space $(W^{1,2}(D),\sE)$ may not be regular on $\ol{D}$, and the associated continuous strong Markov process can only be constructed on some abstract closure of $D$; see \cite{C93,Fu67}. One can always find (see \cite{CF,BC13}) a compact regularizing space $\wt{D}$ that contains $D$ as a dense open subset such that $(W^{1,2}(D),\sE)$ becomes a regular Dirichlet space on $L^2(\wt{D},\wt{m})$, where $\wt{m}$ is the Lebesgue measure on $D$ extended to $\wt{D}$ by setting $\wt{m}(\wt{D}\setminus D)=0$. (The space $\wt D$ of \cite{BC13} is constructed from the topology of $W^{1,2}(D)$ and a countable dense subalgebra. Since $\sE_1^{1/2}$ is equivalent to the $W^{1,2}(D)$-norm, the same $\wt D$ works for \eqref{eq1.1} and for the non-local form \eqref{equ2.4} below.) Since $(W^{1,2}(D),\sE)$ is regular on $L^2(\wt{D},\wt{m})$, there is an associated continuous strong Markov process $\wt{X}$ on $\wt{D}$, called the reflected diffusion process on $\wt{D}$. Let $i=(f_1,\dots,f_d)$ and $\partial\wt{D}=\wt{D}\setminus D$, where $f_k$ is a quasi-continuous extension to $\wt{D}$ of the function $x\mapsto x_k$, which is in $W^{1,2}(D)$. It is shown in \cite{C96} that $i$ maps $\wt{D}$ into the Euclidean closure $\ol{D}$ of $D$ and maps $\partial\wt{D}$ into $\partial D$ except for a subset of $\partial\wt{D}$ of capacity zero. Let $X=i\circ\wt{X}$. We call this projection $X$ of the strong Markov process $\wt{X}$ a reflected diffusion process on $\ol{D}$. In general, $X$ need not be a strong Markov process. It has continuous paths in $\ol D$, because each $f_k$ is quasi-continuous and $\wt X$ is a diffusion (see \cite{C96}). The process $\wt X$ is $\wt m$-symmetric with semigroup $(T_t)$, the measure $\wt m$ is carried by $D$, and $i$ is the identity on $D$. Hence the finite dimensional distributions of $X$ under $\bP_m$ are given by
\begin{equation}\label{eq:fdd}
\bE_m\Big[f_0(X_0)\prod_{l=1}^kf_l(X_{t_l})\Big]=\Big(f_0,\ T_{t_1}\big(f_1\,T_{t_2-t_1}(f_2\cdots T_{t_k-t_{k-1}}f_k)\big)\Big)_{L^2(D,m)}
\end{equation}
for all $0<t_1<\dots<t_k$ and $f_0,\dots,f_k\in C(\ol D)$, where $(T_t)$ is the transition semigroup of $(W^{1,2}(D),\sE)$ on $L^2(D,m)$. Under \assref{A1} we take $\wt D=\ol D$ and \eqref{eq:fdd} is the usual Markov property. Identity \eqref{eq:fdd} is all we shall use about $X$.

\subsection*{The grids} The approximating Markov chains live on the grids $D_n\subset n^{-1}\bZ^d\cap D$ of \cite{BC08}. The grid is built from lattice cubes that stay away from $\partial D$ and are connected to a fixed base point, so that it exhausts $D$ as $n\to\infty$ without ever touching the boundary. Fix an arbitrary $c_*\in (0,1)$ and a point $x_0\in D$. For each $n\in\bN$, let $\sA_n$ be the family of all closed $d$-dimensional cubes $Q\subset D$ with edge length $1/n$ such that
\begin{itemize}
\item[(i)] the vertices of $Q$ belong to $\frac{1}{n}\bZ^d$;
\item[(ii)] the distance from $Q$ to $\partial D$ is greater than $c_*/n$;
\item[(iii)] there exists a sequence of cubes $Q_1,Q_2,\dots,Q_k=Q$ satisfying (i) and (ii), such that $x_0\in Q_1$ and $Q_j\cap Q_{j+1}$ is a $(d-1)$-dimensional cube for all $j=1,\dots,k-1$.
\end{itemize}
Let $\sA_n^\prime$ be the family of all edges and $D_n$ the set of all vertices of the cubes $Q\in\sA_n$, and let $N_n :=\bigcup_{Q\in\sA_n}Q$. We write $\ol{xy}$ for the line segment with endpoints $x$ and $y$. For $z\in n^{-1}\bZ^d$ set $Q_n(z) :=\prod_{i=1}^d[z_i, z_i+\frac{1}{n})$ and
$$D_n^\prime :=\{z\in D_n: \ol{Q_n(z)}\in\sA_n\}.$$
We call the cubes of $\sA_n$ the \emph{selected cubes}, and the half-open cubes $Q_n(z)$, $z\in D'_n$, the \emph{selected cells}. Thus $D'_n$ indexes the selected cubes by their lower corners, and $N_n=\bigcup_{z\in D'_n}\ol{Q_n(z)}$. The sets $N_n$ lie strictly inside $D$, and by Lemma \ref{lem:grid} below they eventually contain every compact subset of $D$.
Let $\Lambda_n$ be the set of $x\in D_n$ which are a vertex of some closed lattice cube of side $1/n$ not belonging to $\sA_n$.
Thus $D_n\setminus\Lambda_n\subset D_n'$ and for $x\in D_n\setminus\Lambda_n$ all $2^d$ lattice cubes having $x$ as a vertex belong to $\sA_n$; we call $\Lambda_n$ the boundary layer of $D_n$.

\begin{lem}\label{lem:grid}
\begin{itemize}
\item[(a)] For every compact set $K\subset D$ there is $n_K$ such that for all $n\ge n_K$ every closed cube $\ol{Q_n(z)}$, $z\in n^{-1}\bZ^d$, that intersects $K$ belongs to $\sA_n$. In particular $K\subset N_n$ and $K\cap n^{-1}\bZ^d\subset D_n\setminus\Lambda_n$ for $n\ge n_K$.
\item[(b)] $m(D\setminus N_n)\to0$ and $n^{-d}\card(\Lambda_n)\to0$ as $n\to\infty$.
\end{itemize}
\end{lem}
\begin{proof}
(a) We first connect $K$ to $x_0$ by a compact set inside $D$, and then show that the lattice cubes surrounding this set are face-connected. Cover $K$ by finitely many open balls $B_1,\dots,B_p$ with $\ol{B_l}\subset D$ and join the center of each $B_l$ to $x_0$ by a polygonal path in $D$; let $K'$ be the union of the closed balls and the paths. Then $K'\subset D$ is compact and path connected. Let $\gamma:=\frac12\dist(K',\partial D)$ and let $n_K$ be such that $2\sqrt d/n_K<\gamma$ and $c_*/n_K<\gamma/2$. For $n\ge n_K$ let $\mathcal B$ be the family of closed lattice cubes of side $1/n$ meeting the closed $\sqrt d/n$-neighborhood of $K'$. Each $Q\in\mathcal B$ lies within distance $2\sqrt d/n<\gamma$ of $K'$, so $Q\subset D$ and $\dist(Q,\partial D)\ge\gamma>c_*/n$; i.e., (i) and (ii) hold. Given $Q,Q'\in\mathcal B$, pick $p\in Q$, $p'\in Q'$ and $q,q'\in K'$ with $|p-q|,|p'-q'|\le\sqrt d/n$, and let $\Gamma$ be the concatenation of the segment $\ol{pq}$, a continuous path in $K'$ from $q$ to $q'$, and $\ol{q'p'}$. Every point of $\Gamma$ is within $\sqrt d/n$ of $K'$, so every lattice cube containing a point of $\Gamma$ is in $\mathcal B$. Following $\Gamma$ we pass through a chain of such cubes in which consecutive cubes share a point of $\Gamma$, and any two lattice cubes sharing a point are joined by a chain of cubes sharing $(d-1)$-faces, all containing that point. Hence $Q$ and $Q'$ are joined by a face-connected chain inside $\mathcal B$. Since the cube containing $x_0$ is in $\mathcal B$, condition (iii) holds for every $Q\in\mathcal B$, so $\mathcal B\subset\sA_n$; the cubes meeting $K$ are in $\mathcal B$.

(b) Fix a compact set $K\subset D$ and choose $r>0$ so that its closed $r$-neighborhood lies in $D$. By (a), for all sufficiently large $n$ we have $K\subset N_n$ and no lattice point in this neighborhood belongs to $\Lambda_n$. Since $\sqrt d/n<r$ eventually, every selected cube meeting $K$ has all its vertices in the neighborhood.

Thus every vertex of $\Lambda_n$ belongs to a selected cube contained in $D\setminus K$. These cubes have disjoint interiors, volume $n^{-d}$ and $2^d$ vertices each. Hence
\[
 m(D\setminus N_n)\le m(D\setminus K),\qquad
 n^{-d}\card\Lambda_n\le 2^d m(D\setminus K).
\]
Both conclusions follow by exhausting $D$ with compact sets.
\end{proof}

\subsection*{The Markov chains} Let $X^n$ be the continuous time Markov chain on $D_n$ whose Dirichlet form on $L^2(D_n,m_n)$ is
\begin{align}\label{eq2.2}
\sE^n(f,g)=n^{2-d}\sum_{x,y\in D_n}\big(f(x)-f(y)\big)\big(g(x)-g(y)\big)C_{x,y}^n,
\end{align}
for $f,g\in L^2(D_n,m_n)$, where $m_n(x) :=\dfrac{v_n(x)}{2d}n^{-d}$, $v_n(x)$ is the degree of the vertex $x$ in the graph $(D_n,\sA_n')$, and $C_{x,y}^n : D_n\times D_n\rightarrow \bR_+$ is the conductance between $x,y\in D_n$, which is symmetric: $C^n_{x,y}=C^n_{y,x}$ for all $x,y\in D_n$ (we put $C^n_{x,x}=0$). Since $D_n$ is finite, $\sE^n$ is defined on all of $L^2(D_n,m_n)$. The sum in \eqref{eq2.2} is over ordered pairs; the corresponding generator is
\begin{equation}\label{eq:gen}
\mathcal L^nf(x)=\frac{2n^{2-d}}{m_n(x)}\sum_{y\in D_n}C^n_{x,y}\big(f(y)-f(x)\big)=\frac{4d\,n^2}{v_n(x)}\sum_{y\in D_n}C^n_{x,y}\big(f(y)-f(x)\big),
\end{equation}
that is, $X^n$ jumps from $x$ to $y$ at rate $4dn^2C^n_{x,y}/v_n(x)$, and $1\le v_n(x)\le 2d$. The Markov chain $X^n$ is symmetric with respect to $m_n$. The measure $m_n$ has total mass $m_n(D_n)=n^{-d}\card(\sA'_n)/d$, and by Lemma \ref{lem:grid} we have $m_n(x)=n^{-d}$ for $x\in D_n\setminus\Lambda_n$, $m_n(x)\le n^{-d}$ for all $x$, and $m_n$ converges weakly to $m$ on $\ol D$; see Lemma \ref{lem:compare}(c) below.

\subsection*{Conditions on the conductances}
We first describe the paths used in the short-jump condition and in the definition of the effective diffusion matrix. If $k=(k_1,\dots,k_d)\in\bZ^d$, let $\sP(k)$ be the union of the line segment from $0$ to $(k_1,0,\dots,0)$, the line segment from $(k_1,0,\dots,0)$ to $(k_1,k_2,0,\dots,0)$, $\dots$, and the line segment from $(k_1,\dots,k_{d-1},0)$ to $k$. For $x,y\in n^{-1}\bZ^d$ we call $x+n^{-1}\sP(n(y-x))$ the canonical lattice path from $x$ to $y$; it consists of $|y-x|_n:=n\sum_{i=1}^d|(y-x)_i|$ unit edges of length $1/n$ and $|y-x|_n\le\sqrt d\,n|y-x|$. The path from $y$ to $x$ is in general different.

The first three conditions below enter the main theorems. We also record two bounds used for finite-range chains and the moment condition used for tightness. Our notation is adapted from \cite{bass2008symmetric}.
\begin{itemize}
\assitem{B1}\label{ass:B1} There exist $M_0\ge 1$ and $\delta_0>0$, independent of $n$, such that for every $n$ and every edge $\ol{xy}\in\sA'_n$ there exist $N\ge2$ and points $x_1=x,x_2,\dots,x_N=y$ in $D_n\cap B(x,M_0/n)$ with $C^n_{x_l,x_{l+1}}\ge\delta_0$ for $l=1,\dots,N-1$. (Removing loops we may and do assume that the $x_l$ are distinct, so that $N\le (2M_0+1)^d$.)
\assitem{B2}\label{ass:B2} There exists a nonincreasing function $\varphi_0 : [1,\infty)\rightarrow\bR_+$, independent of $n$, with $\sum_{i=1}^\infty i^{d+1}\varphi_0(i)<\infty$ such that
$$C_{x,y}^n\le\varphi_0(n|x-y|)\quad\text{for all}~x\ne y\in D_n.$$
\assitem{B3}\label{ass:B3} There are $\rho_0\in(0,\infty]$ and $n_0\in\bN$ such that for all $n\ge n_0$ and all $x,y\in D_n$ with $0<|x-y|\le\rho_0$ and $C^n_{x,y}>0$, all unit edges of the canonical lattice path $x+n^{-1}\sP(n(y-x))$ belong to $\sA'_n$. (Since $C^n$ is symmetric, the same then holds for the path from $y$ to $x$.)
\assitem{B4}\label{ass:B4} There exist $c_1, c_2>0$, independent of $n$, such that
$$c_1\le\nu^n_x :=\sum_{y\in D_n}C_{x,y}^n\le c_2\quad\text{for all}~x\in D_n.$$
\assitem{B5}\label{ass:B5} $C_{x,y}^n$ is of bounded range: there is $R\in [1,\infty)$, independent of $n$, such that
$$|x-y|>\frac{R}{n}\Rightarrow C_{x,y}^n=0\quad\text{for any}~x,y\in D_n.$$
\assitem{M}\label{ass:M} (Uniform second moment condition.) There is $c_0<\infty$ such that
$$\sup_n\sup_{x\in D_n}\sum_{y\in D_n}n^2|x-y|^2C_{x,y}^n\le c_0 .$$
\end{itemize}
Condition \assref{B1} controls the grid edge energy by $\sE^n$ (Lemma \ref{lem:compare}). Condition \assref{B2} controls the contribution of long jumps. For finite-range chains it suffices to check the upper bound in \assref{B4} and \assref{B5}, since then $\varphi_0(t)=c_2\mathbf 1_{\{t\le R\}}$ is an admissible envelope.

\begin{lem}\label{lem:bounds}
Condition \assref{B2} implies \assref{M}. Conditions \assref{B1} and \assref{M} together imply \assref{B4}.
\end{lem}
\begin{proof}
Under \assref{B2}, group the lattice points $y$ by $i\le n|x-y|<i+1$. Each shell contains at most $c_d(i+1)^{d-1}$ points, so monotonicity gives
\begin{equation}\label{eq:M}
\begin{split}
\sum_{y\in D_n}n^2|x-y|^2C_{x,y}^n&\le\sum_{i=1}^\infty\ \sum_{y:\,i\le n|x-y|<i+1}(n|x-y|)^2\varphi_0(n|x-y|)\\
&\le c_d\sum_{i=1}^\infty(i+1)^{d+1}\varphi_0(i)=:c_3<\infty .
\end{split}
\end{equation}
For later use, define the tail for $R\ge1$ by
\begin{equation}\label{eq:tau}
\tau(R):=\sum_{i\ge\lfloor R\rfloor}(i+1)^{d+1}\varphi_0(i)\ \longrightarrow\ 0\quad\text{as }R\to\infty.
\end{equation}
Restricting the same sum to $i\ge\lfloor R\rfloor$ gives
$$\sup_n\sup_{x\in D_n}\sum_{y:\,|x-y|>R/n}n^2|x-y|^2C^n_{x,y}\le c_d\,\tau(R).$$
Since $C^n_{x,x}=0$ and $n|x-y|\ge1$ for $y\ne x$, \assref{M} gives $\nu_x^n\le c_0$. Every vertex $x\in D_n$ is an endpoint of a grid edge, and hence an endpoint of the sequence $x_1,\dots,x_N$ in \assref{B1} for this edge. The step of this sequence at $x$ has conductance at least $\delta_0$. By the symmetry of the conductances, $\nu_x^n\ge\delta_0$.
\end{proof}

\subsection*{The effective diffusion matrix} Condition \assref{M} suffices for tightness by Theorem \ref{thm3.1}. To identify the limit, the conductances must be related to $A$. A jump from $y$ to $z$ with $|z-y|>1/n$ contributes to the diffusivity at every point it crosses, not only at its endpoints. Following \cite{bass2008symmetric}, we attribute each jump to the unit edges of a fixed lattice path from $y$ to $z$ and sum the contributions crossing a given edge. For $z\in n^{-1}\bZ^d$ and $1\le i\le d$, let
\begin{align*}
L_z^i:=\big\{&(y,x)\in (n^{-1}\bZ^d)^2:\ y+n^{-1}\sP(n(x-y))\\
&\text{contains the line segment from}\ z\ \text{to}\ z+n^{-1}e_i\big\}.
\end{align*}
We note that $(y,x)\in L_z^i$ if and only if $x_l=z_l$ for $l=1,\dots,i-1$, $y_l=z_l$ for $l=i+1,\dots,d$ and $z_i\in [y_i\wedge x_i, x_i\vee y_i)$. So for fixed $k=x-y$, the number of $y$ with $(y,y+k)\in L_z^i$ is at most $n|k_i|$.

We first define the effective diffusion matrix $A^{(n)}$ at the lower corners of the selected cells. For $x\in D'_n$, set $A^{(n)}(x)=(a^{(n)}_{ij}(x))$, where
\begin{equation}\label{eq4.1}
 a^{(n)}_{ij}(x):=\sum_{(y,z)\in L_x^i} C^n_{y,z}\,n(z-y)_j\,\sgn((z-y)_i),
 \qquad x\in D'_n .
\end{equation}
Here we extend $C^n$ by zero outside $D_n\times D_n$. We extend $A^{(n)}$ to $\bR^d$ by assigning each half-open cell $Q_n(z)$ with $z\in D'_n$ the value at its lower corner and setting the matrix to zero elsewhere. In particular, $A^{(n)}$ vanishes at every vertex in $D_n\setminus D'_n$.

The matrix $A^{(n)}(x)$ built from the conductances need not be a symmetric matrix for finite $n$; only its limit $A$ is.
Under \assref{B2}, $A^{(n)}$ is uniformly bounded: grouping the pairs $(y,z)\in L^i_x$ according to $k=z-y$ and using the counting remark above,
\begin{equation}\label{eq:abound}
|a^{(n)}_{ij}(x)|\le\sum_{k\in n^{-1}\bZ^d\setminus\{0\}}n|k_i|\cdot n|k|\,\varphi_0(n|k|)\le c_3 ,
\end{equation}
with $c_3$ as in \eqref{eq:M}. Moreover, if $C^{n,R}_{x,y}:=C^n_{x,y}\mathbf 1_{\{|x-y|\le R/n\}}$ and $A^{(n,R)}$ is defined by \eqref{eq4.1} with $C^{n,R}$ in place of $C^n$, the same computation gives
\begin{equation}\label{eq:atrunc}
\sup_x|a^{(n,R)}_{ij}(x)-a^{(n)}_{ij}(x)|\le\sum_{k:\,n|k|>R}n^2|k|^2\varphi_0(n|k|)\le c_d\,\tau(R).
\end{equation}
For the operator norm, every $d\times d$ matrix $M=(m_{ij})$ satisfies $\max_{i,j}|m_{ij}|\le|M|\le d\max_{i,j}|m_{ij}|$. Hence \eqref{eq:abound} and \eqref{eq:atrunc} also bound the matrices themselves. Replacing $c_3$ by $d\,c_3$, which does not affect \eqref{eq:M} and \eqref{eq:abound}, we obtain
\begin{equation}\label{eq:normbound}
\|A^{(n)}\|_\infty\le c_3,
\qquad
\sup_x|A^{(n,R)}(x)-A^{(n)}(x)|\le c_d\,\tau(R).
\end{equation}

For a nearest neighbor chain, only the two orientations of the edge from $x$ to $x+e_i/n$ contribute to row $i$ of \eqref{eq4.1}. Thus for $x\in D'_n$ we have $a^{(n)}_{ii}(x)=2C^n_{x,x+e_i/n}$ and $a^{(n)}_{ij}(x)=0$ for $i\ne j$.
For $x\in D'_n$, the quantity $a^{(n)}_{ij}(x)$ is the total conductance of jumps crossing the edge from $x$ to $x+e_i/n$, weighted by their $j$-th displacement. The identification of the limit rests on the following assumption.
\begin{itemize}
\assitem{C1}\label{ass:C1} $A^{(n)}$ converges to $A$ uniformly on compact subsets of $D$.
\end{itemize}
\begin{rem}[Examples]\label{rem:example}
(a) Let $A$ be diagonal and put $C^n_{x,y}:=\frac14\big(a_{ii}(x)+a_{ii}(y)\big)$ if $\ol{xy}\in\sA'_n$ is parallel to $e_i$, and $C^n_{x,y}:=0$ otherwise. Then \assref{B1} holds with $M_0=2$, $\delta_0=\lambda_0^{-1}/2$, \assref{B3} trivially, \assref{B4} with $c_1=\lambda_0^{-1}/2$, $c_2=d\lambda_0$, and \assref{B5} with $R=1$ (hence \assref{B2} also holds); moreover $a^{(n)}_{ii}(x)=\frac12\big(a_{ii}(x)+a_{ii}(x+e_i/n)\big)$ for $x\in D'_n$, so \assref{C1} follows from the continuity of $A$. Thus Theorem \ref{thm2.1} applies via \assref{B3} on every bounded domain.

(b) For a nearest neighbor Markov chain $a^{(n)}_{ij}=0$ for $i\ne j$, so non-diagonal limits $A$ require conductances between lattice points which are not neighbors, as in \cite{stroock1997markov,bass2008symmetric}. A construction which works for every continuous uniformly elliptic diffusion matrix $A$ is given in Proposition \ref{prop:construct-diffusion}.
\end{rem}

Let $\bD([0,\infty), \ol{D})$ denote the space of all c\`adl\`ag functions from $[0,\infty)$ to $\ol{D}$ equipped with the Skorokhod $J_1$ topology; see \cite{ethier2009markov,jacod2013limit}. All our weak convergence statements are for the finite measures $\bP^n_{m_n}$ and $\bP_m$ on $\bD([0,\infty),\ol D)$; equivalently, $m_n(D_n)\to m(D)$ and the normalized laws converge weakly. Since the limit laws are stationary, the limit process $X$ has no fixed time of discontinuity, that is, no time $t$ with $\bP_m(X_t\ne X_{t-})>0$. (Stationarity would otherwise produce uncountably many such times.) Hence weak convergence on $\bD([0,\infty),\ol D)$ implies weak convergence on $\bD([0,T],\ol D)$ for every $T>0$.

\subsection*{Main results}

The two alternatives in our diffusion theorem concern the boundary. Under \assref{A1} we use the dense class $C_b^1(\ol D)$, whose members have globally Lipschitz extensions. On a general domain the test functions in \S\ref{Section 6} are smooth only in $D$. To control their increments we instead impose the short-jump path condition \assref{B3}. For nearest neighbor chains, \assref{B3} allows jumps only along edges of $\sA'_n$ for large $n$. Under \assref{B5}, every jump has length at most $R/n\le\rho_0$ eventually. For unbounded lattice range, Lemma \ref{lem:truncate} will allow us to discard jumps longer than a suitable $r_n\to0$.

\begin{thm}[Reflected diffusions]\label{thm2.1}
Let $D$ be a bounded domain and let $X$ be the reflected diffusion on $\ol D$ associated with \eqref{eq1.1}. Suppose the conductances of the chains $X^n$ in \eqref{eq2.2} satisfy \assref{B1}, \assref{B2} and \assref{C1}. Assume in addition that at least one of the following holds:
\begin{itemize}
\item[(i)] $D$ satisfies the density condition \assref{A1}.
\item[(ii)] The conductances satisfy the path condition \assref{B3}.
\end{itemize}
Then $\{X^n,\bP^n_{m_n}\}$ converges weakly to $\{X,\bP_m\}$ on $\bD([0,\infty),\ol D)$.
\end{thm}

\begin{rem}[Finite range]\label{rem:finite-range}
Under \assref{B5}, one can replace \assref{B2} in either case by the upper bound in \assref{B4}. The lower bound on the total conductance follows from \assref{B1} as in Lemma \ref{lem:bounds}.
\end{rem}

Our second theorem concerns limits with jumps. The conductances are split at a vanishing scale $\varepsilon_n$ into a local part, which produces the diffusion matrix, and a non-local part, which produces the jump kernel. Let $j:D\times D\to[0,\infty)$ be a measurable symmetric function and write, whenever the integrals are well defined,
\begin{equation}\label{eq:GJ}
\begin{split}
\sG_J(f,g)&:=\int_{D\times D\setminus d_0}\big(f(x)-f(y)\big)\big(g(x)-g(y)\big)j(x,y)\,dx\,dy,\\
\sG_C(f,g)&:=\int_D\nabla f\cdot A(x)\nabla g\,dx,
\end{split}
\end{equation}
where $d_0$ is the diagonal. For now we allow $\sG_J(f,f)$ to be infinite. Under the hypotheses of Theorem \ref{thm:jumps}, Lemma \ref{lem:jump-bound} below shows that
\begin{equation}\label{eq:jump-bound}
 \sG_J(f,f)\le c_J\|f\|_{1,2}^2,\qquad f\in W^{1,2}(D).
\end{equation}
This estimate follows from the discrete conditions. The geometric issue on a general domain is that two points close in Euclidean distance may be far apart inside $D$. Condition \assref{B3} lets us control short jumps by increments along grid edges, even in this situation.

By Cauchy--Schwarz, \eqref{eq:jump-bound} makes the mixed jump integral finite for all $f,g\in W^{1,2}(D)$. We may therefore set
\begin{equation}\label{equ2.4}
 \sG(f,g):=\sG_C(f,g)+\sG_J(f,g),\qquad f,g\in W^{1,2}(D).
\end{equation}
By \eqref{eq:ue} and \eqref{eq:jump-bound}, $\sG(f,f)+\|f\|_2^2$ is comparable to $\|f\|_{1,2}^2$, so the form is closed. Normal contractions decrease both energies, hence $\sG$ is a symmetric Dirichlet form on $L^2(D,m)$.

We now construct the process associated with \eqref{equ2.4} under \eqref{eq:jump-bound}. On the regularizing space $\wt D$ introduced above, the forms $\sE$ and $\sG$ have the same domain and equivalent form norms. Hence every core for $\sE$ is also a core for $\sG$, so $\sG$ is regular on $L^2(\wt D,\wt m)$. Let $\wt Z$ be its associated Hunt process and $(T_t)$ its semigroup. Since $1\in W^{1,2}(D)$ and $\sG(1,g)=0$ for every $g\in W^{1,2}(D)$, the generator annihilates $1$. Thus $T_t1=1$ and the process is conservative.

To see why we can use the same projection $i=(f_1,\ldots,f_d)$, note that the corresponding $1$-capacities satisfy
\[
 \operatorname{Cap}_{\sE}(B)\le \operatorname{Cap}_{\sG}(B)
 \le C\operatorname{Cap}_{\sE}(B),\qquad B\subset\wt D .
\]
Indeed, $\sE_1(g,g)\le\sG_1(g,g)\le C\sE_1(g,g)$, and the two capacities are obtained by taking infima over the same admissible functions on open sets and then by outer approximation. Thus the two forms have the same polar sets, and each $f_k$ is also $\sG$-quasi-continuous. Under the initial measure $\wt m$, $\wt Z$ almost surely avoids the exceptional set of the projection and each $f_k(\wt Z_t)$ has c\`adl\`ag paths by the quasi-continuity property recalled above \cite{CF,FOT}. Consequently $Z:=i\circ\wt Z$ has c\`adl\`ag paths in $\ol D$.

Since $\wt m$ is carried by $D$ and $i$ agrees with the identity there, the Markov property of $\wt Z$ gives \eqref{eq:fdd} for $Z$ under $\bP_m$ with the semigroup $(T_t)$ of $\sG$. We call $Z$ the reflected diffusion with jumps on $\ol D$.

Let us fix a decreasing sequence $\{\varepsilon_n\}$ with $1\ge\varepsilon_n\searrow 0$ and define $C_C^n(x,y)$, $C_J^n(x,y)$ on $D_n\times D_n$ by
\begin{equation*}
C_C^n(x,y) :=
\begin{cases}
C^n_{x,y},& \text{if $|x-y|\le\varepsilon_n$,}\\
0, & \text{otherwise,}
\end{cases}
\qquad C_J^n(x,y) :=C^n_{x,y}-C_C^n(x,y).
\end{equation*}
Define the Dirichlet forms corresponding to $C_C^n$ and $C_J^n$, which we consider as the ``continuous part'' and the ``jump part'' of $(\sE^n,L^2(D_n,m_n))$: for $f,g\in L^2(D_n,m_n)$,
\begin{align}
\begin{split}
&\sE_C^n(f,g)=n^{2-d}\sum_{x,y\in D_n}\big(f(x)-f(y)\big)\big(g(x)-g(y)\big)C_C^n(x,y),\\
&\sE_J^n(f,g)=n^{2-d}\sum_{x,y\in D_n}\big(f(x)-f(y)\big)\big(g(x)-g(y)\big)C_J^n(x,y),
\end{split}
\end{align}
so that $\sE^n=\sE^n_C+\sE^n_J$. For the local part we use the same convention as in \eqref{eq4.1}. Extend $C_C^n$ by zero outside $D_n\times D_n$ and set
\begin{equation}
 a^{(n)}_{C,ij}(x):=\sum_{(y,z)\in L_x^i}C_C^n(y,z)\,n(z-y)_j\,\sgn((z-y)_i),
 \qquad x\in D'_n .
\end{equation}
The matrix $A_C^{(n)}$ takes the value $(a^{(n)}_{C,ij}(z))$ on each $Q_n(z)$ with $z\in D'_n$ and is zero elsewhere. We also define the piecewise constant kernel
\begin{equation}\label{eq:Jn}
J^n(x,y):=\begin{cases}n^{d+2}C^n_J(z,z')&\text{if }x\in Q_n(z),\ y\in Q_n(z'),\ z,z'\in D'_n,\\ 0&\text{otherwise}.\end{cases}
\end{equation}

We make the following assumption for the jump case.
\begin{itemize}
\assitem{C2}\label{ass:C2}\assmark{i}\label{ass:C2i}(i) $A^{(n)}_C$ converges to $A$ uniformly on compact subsets of $D$.

\noindent\assmark{ii}\label{ass:C2ii}(ii) There is a function $\phi:(0,\infty)\to[0,\infty)$, bounded on compact subsets of $(0,\infty)$, such that
\[
 C^n_J(x,y)\le n^{-d-2}\phi(|x-y|)\qquad (n\ge1,\ x,y\in D_n,\ x\ne y)
\]
and, with $\Gamma_n=\{k\in n^{-1}\bZ^d:0<|k|\le\operatorname{diam}D\}$,
\begin{equation}\label{eq:kappa}
 \kappa(N):=\sup_n n^{-d}\sum_{\substack{k\in\Gamma_n\\ |k|<1/N}}
 |k|^2\phi(|k|)\longrightarrow0\qquad(N\to\infty).
\end{equation}

\noindent\assmark{iii}\label{ass:C2iii}(iii) The rescaled kernels converge almost everywhere off the diagonal,
\begin{equation}\label{equ2.9}
 J^n(x,y)\longrightarrow j(x,y)
 \qquad\text{for a.e. }(x,y)\in(D\times D)\setminus d_0 .
\end{equation}
\end{itemize}
Condition \assref{C2}\assref{C2ii} also gives the global bound
\begin{equation}\label{equ2.8}
 \sup_n n^{-d}\sum_{k\in\Gamma_n}(1\wedge |k|^2)\phi(|k|)<\infty .
\end{equation}
Indeed, choose $N_0$ so large that $\kappa(N_0)<\infty$ and $1/N_0<\operatorname{diam}D$. The terms with $|k|<1/N_0$ contribute at most $\kappa(N_0)$. On the remaining annulus $\phi$ is bounded and $\sup_n n^{-d}\card\Gamma_n<\infty$ since $D$ is bounded.

For example, $\phi(t)=t^{-d-\alpha}$ with $0<\alpha<2$ gives $\kappa(N)\le cN^{\alpha-2}$. More generally, if $\phi$ is nonincreasing and $\int_0^1 t^{d+1}\phi(t)\,dt<\infty$, then \eqref{eq:kappa} follows by summing over the annuli $r/2\le |k|<r$ with $r=2^{-\ell}/N$, $\ell\ge0$. Each nonempty annulus contains at most $c_d(nr)^d$ lattice points, so its contribution is at most
\[
 c_d r^{d+2}\phi(r/2)\le c_d\int_{r/4}^{r/2} t^{d+1}\phi(t)\,dt .
\]
Summing gives a bound tending to zero uniformly in $n$.

\begin{thm}[Reflected diffusions with jumps]\label{thm:jumps}
Let $D$ be a bounded domain and let $j$ be a nonnegative measurable symmetric kernel on $D\times D$. Let $X^n$ be the Markov chains on $D_n$ corresponding to \eqref{eq2.2} with conductances $C^n=C_C^n+C_J^n$. Suppose that $C^n$ satisfies \assref{B1} and \assref{B3}, $C_C^n$ satisfies \assref{B2}, and \assref{C2} holds. Then \eqref{eq:jump-bound} holds and $\{X^n,\bP^n_{m_n}\}$ converges weakly on $\bD([0,\infty),\ol D)$ to $\{Z,\bP_m\}$, where $Z$ is the reflected diffusion with jumps associated with \eqref{equ2.4}.
\end{thm}

\begin{rem}\label{rem:jump-moments}
For the full chain in Theorem \ref{thm:jumps}, \assref{M} follows by adding the bounds for the two parts. Lemma \ref{lem:bounds} applies to $C_C^n$, while \assref{C2}\assref{C2ii} gives
\[
 \sum_y n^2|x-y|^2 C_J^n(x,y)
 \le n^{-d}\sum_{k\in\Gamma_n}|k|^2\phi(|k|).
\]
This is uniformly bounded by \eqref{equ2.8} since $D$ is bounded. Thus \assref{B4} again follows from \assref{B1} and \assref{M}. Imposing \assref{B5} on the full chain would force $j=0$ almost everywhere. Condition \assref{B3} leaves the canonical paths of jumps longer than $\rho_0$ unrestricted.
\end{rem}

The next two sections establish tightness and give a common criterion for identifying the limit. \S\ref{Section 5}--\S\ref{Section 7} verify the criterion for the two theorems. \S\ref{sec:construction} gives explicit conductances.

\section{Tightness}\label{Section 3}

We prove tightness under the uniform second moment condition \assref{M}. The main point is to estimate the continuous drift in Dynkin's formula using the forward and backward martingales on the same time interval. We first recall the two moduli of continuity used below. For a real c\`adl\`ag path $x$ and $T,\theta>0$, let
\begin{eqnarray*}
w_T(x,\theta) &:=& \sup\{|x_t-x_s|:\ s,t\in[0,T],\ |t-s|\le\theta\}, \\
w'_T(x,\theta) &:=& \inf_{\{t_i\}}\max_{i}\sup_{s,t\in[t_{i-1},t_i)}|x_t-x_s|,
\end{eqnarray*}
where the infimum is over all partitions $0=t_0<t_1<\dots<t_r=T$ with $t_i-t_{i-1}\ge\theta$ for $i<r$ (only the last interval may be shorter than $\theta$). A sequence of (laws of) processes $\{Y^n\}$ with paths in $\bD([0,\infty),\bR)$ is \emph{tight} (i.e.\ relatively compact for the weak convergence of laws on $\bD([0,\infty),\bR)$) if and only if for every $T>0$ and $\epsilon>0$, $\{\sup_{t\le T}|Y^n_t|\}_n$ is tight and $\lim_{\theta\downarrow0}\limsup_n\bP(w'_T(Y^n,\theta)\ge\epsilon)=0$ \cite[VI.3.21]{jacod2013limit}; it is C-tight (tight with all limit points carried by continuous paths) if and only if the same holds with $w_T$ in place of $w'_T$ \cite[VI.3.26]{jacod2013limit}. If $\{Y^n\}$ is tight and $\{V^n\}$ is C-tight then $\{Y^n+V^n\}$ is tight \cite[VI.3.33]{jacod2013limit}. All these statements are formulated for probability measures; they apply verbatim to finite measures whose total masses converge to a positive limit.

The last interval in a partition for $w'_T$ may be short. After reflection it becomes the first interval, so the reflected partition need not be admissible for $w'_T$. We will use it only to estimate the ordinary modulus of a continuous function.

\begin{lem}\label{lem:sum}
Let $x,y$ be real c\`adl\`ag paths on $[0,T]$, with $y(0-)=y(0)$. Suppose that $b$ is continuous on $[0,T]$ and that for some constant $c$,
\[
 2b(t)=c-x(t)+y((T-t)-),\qquad 0\le t\le T .
\]
Then for $0<\theta<T$,
\begin{equation}\label{eq:modulus}
 w_T(b,\theta/2)\le \tfrac32\big(w'_T(x,\theta)+w'_T(y,\theta)\big).
\end{equation}
\end{lem}
\begin{proof}
Fix $\delta>0$. Choose admissible partitions $0=t_0<\cdots<t_p=T$ for $x$ and $0=s_0<\cdots<s_q=T$ for $y$ so that the oscillations on the respective half-open intervals are at most
\[
 \alpha=w'_T(x,\theta)+\delta,\qquad
 \beta=w'_T(y,\theta)+\delta .
\]
Form a single partition from the points $t_i$ and $T-s_j$. Let $a<a'$ be two consecutive points of this partition. As $t$ varies in $(a,a')$, the time $t$ stays in a single interval of the first partition and $T-t$ stays in a single interval of the second. The values $y((T-t)-)$ are limits of values of $y$ within that same interval. Hence the oscillation of $b$ on $(a,a')$ is at most $(\alpha+\beta)/2$. By continuity of $b$ the bound holds on $[a,a']$ as well.

Now take $0\le u<v\le T$ with $v-u\le\theta/2$. Within each original partition, any two distinct \emph{interior} partition points are at distance at least $\theta$. The same remains true after reflection. Thus $(u,v)$ contains at most one point from each family, and these points divide $[u,v]$ into at most three pieces. Applying the preceding bound to each piece gives
\[
 |b(v)-b(u)|\le 3(\alpha+\beta)/2 .
\]
Take the supremum over $u,v$ and let $\delta\downarrow0$.
\end{proof}

\begin{thm}\label{thm3.1}
Let $D$ be a bounded domain and let $X^n$ be the Markov chains on $D_n$ corresponding to \eqref{eq2.2} with conductances satisfying \assref{M}. Then the laws $\{\bP^n_{m_n}, n\ge 1\}$ of $\{X^n, n\ge 1\}$ are tight in $\bD([0,\infty),\ol{D})$.
\end{thm}
\begin{proof}
By \cite[Theorem 3.9.1]{ethier2009markov}, since $\ol D$ is compact and $C^1_b (\ol D)$ is dense in $C(\ol D)$, it suffices to show that for every $f\in C^1_b(\ol D)$, $\{f(X^n)\}_{n\ge 1}$ is tight in $\bD([0,\infty), \bR)$ under $\bP^n_{m_n}$.

Write $\bP_n=\bP^n_{m_n}/m_n(D_n)$ for the normalized stationary law. Fix $f\in C_b^1(\ol D)$ and put
\begin{equation}\label{eq:dynkin}
 B_t^n=\int_0^t\mathcal L^nf(X_s^n)\,ds,\qquad
 M_t^n=f(X_t^n)-f(X_0^n)-B_t^n .
\end{equation}

\emph{Step 1 (the forward martingale).}
By Dynkin's formula, $M^n$ is a square-integrable martingale starting at zero. By \eqref{eq:gen}, the Lipschitz bound on $f$ and \assref{M}, its predictable quadratic variation satisfies
\[
 \frac{d\langle M^n\rangle_t}{dt}
 =\frac{4dn^2}{v_n(X^n_{t-})}\sum_{y\in D_n} C^n_{X^n_{t-},y}
 \big(f(y)-f(X^n_{t-})\big)^2
 \le 4dc_0\|\nabla f\|_\infty^2=:C_f
\]
for almost every $t$. Write $\bE_n$ for expectation under $\bP_n$. For any $T>0$, Doob's inequality gives $\bE_n[\sup_{t\le T}|M_t^n|^2]\le4C_fT$. For stopping times $\tau\le\sigma\le\tau+\delta$ with $\tau\le T$, optional sampling gives
\[
 \bE_n|M_\sigma^n-M_\tau^n|^2
 =\bE_n\big[\langle M^n\rangle_\sigma-\langle M^n\rangle_\tau\big]
 \le C_f\delta .
\]
Thus the increments tend to zero in probability uniformly in $n$ and the stopping times as $\delta\downarrow0$. Aldous' criterion \cite{Ald78} gives tightness of $\{M^n\}$.

\emph{Step 2 (time reversal on $[0,T]$).}
Fix $T>0$ and set $\widehat X_s^n=X^n_{(T-s)-}$ for $0\le s\le T$, with $X^n_{0-}=X^n_0$. By reversibility under $\bP_n$, $\widehat X^n$ has the same law on $[0,T]$ as the restriction of $X^n$ to this interval \cite[Lemma 3.5]{chen2008stochastic}. Define $\widehat M^n$ by \eqref{eq:dynkin} with $\widehat X^n$ in place of $X^n$. Thus $\widehat M^n$ and $M^n$ also have the same law on $[0,T]$.

To express the drift in terms of these two paths, observe that $\widehat X_T^n=X_0^n$ and $\widehat X^n_{(T-t)-}=X_t^n$ for $0\le t<T$ by right continuity. At $t=T$ the latter equality holds almost surely because the chain has no jump at the deterministic time $T$. We use the convention that the left limit at zero equals the initial value. Changing variables in the drift integral gives
\[
 \int_{T-t}^T\mathcal L^nf(\widehat X_s^n)\,ds
 =\int_0^t\mathcal L^nf(X_u^n)\,du=B_t^n ,
\]
since replacing $X_u^n$ by $X_{u-}^n$ does not change the integral. Consequently,
\begin{align*}
 \widehat M_T^n-\widehat M_{(T-t)-}^n
 &= f(X_0^n)-f(X_t^n)-B_t^n\\
 &=-M_t^n-2B_t^n .
\end{align*}
This is the Lyons--Zheng decomposition \cite{lyons1988crossing,chen2008stochastic}, written in the form needed for Lemma \ref{lem:sum}.

\emph{Step 3 (the continuous drift).}
Apply Lemma \ref{lem:sum} pathwise with $x=M^n$, $y=\widehat M^n$ and $c=-\widehat M_T^n$. By \eqref{eq:modulus} and equality in law on $[0,T]$,
\begin{align*}
 \bP_n\big(w_T(B^n,\theta/2)\ge\epsilon\big)
 &\le \bP_n\big(w'_T(M^n,\theta)\ge\epsilon/3\big)
 +\bP_n\big(w'_T(\widehat M^n,\theta)\ge\epsilon/3\big)\\
 &=2\bP_n\big(w'_T(M^n,\theta)\ge\epsilon/3\big).
\end{align*}
By Step 1, the limit superior in $n$ of the last expression tends to zero as $\theta\downarrow0$. Moreover,
\[
 \sup_{t\le T}|B_t^n|\le2\|f\|_\infty+\sup_{t\le T}|M_t^n|
\]
is tight. Since $T$ was arbitrary, these two estimates establish C-tightness of $\{B^n\}$. Finally, $\{f(X_0^n)+B^n\}$ is also C-tight because the initial values are bounded. Adding $M^n$ now gives tightness of $f(X^n)$ by \cite[VI.3.33]{jacod2013limit}.
\end{proof}

\begin{rem}
If in addition $\sup_{x\in D_n}\sum_{y:|x-y|>\epsilon}n^2|x-y|^2C^n_{x,y}\to0$ for every $\epsilon>0$ (which holds under \assref{B2} by \eqref{eq:tau}), then by the L\'evy system formula
$$\bP^n_{m_n}\Big(\sup_{t\le T}|\Delta X^n_t|>\epsilon\Big)\le 4d\,T\,m_n(D_n)\,\epsilon^{-2}\sup_x\sum_{|x-y|>\epsilon}n^2|x-y|^2C^n_{x,y}\longrightarrow0,$$ so every limit point of $\{X^n\}$ is concentrated on continuous paths \cite[VI.3.26]{jacod2013limit}. We shall not need this, since the limit will be identified directly.
\end{rem}

\section{Identification of the Limit: A General Scheme}\label{Section 4}
This section contains the analytic part of the proof. \S\ref{sub:compare} sets up the comparison between functions on $D_n$ and on $D$ and the notions of weak and strong convergence. \S\ref{sub:key} proves the local comparison of Dirichlet forms (Proposition \ref{prop:key}). \S\ref{sub:scheme} shows that tightness together with this comparison implies weak convergence of the Markov chains (Proposition \ref{prop:scheme}). The main theorems then follow by verifying the hypotheses of Proposition \ref{prop:scheme} in each setting.

\subsection{\texorpdfstring{Comparing functions on $D_n$ and on $D$}{Comparing functions on Dn and on D}}\label{sub:compare}
We compare functions on the grids with functions on $D$ by restriction in one direction and piecewise constant extension in the other. For a function $g$ on $D$ write $g_n=g|_{D_n}$. For a function $u$ on $D_n$ and $x\in Q_n(z)$ with $z\in D'_n$, set
\begin{equation}\label{eq:forward}
 \pi_nu(x)=u(z),\qquad
 D_i^nu(x)=n\big(u(z+e_i/n)-u(z)\big),\quad 1\le i\le d .
\end{equation}
Both endpoints of each of these edges belong to $D_n$ because $\ol{Q_n(z)}$ is a selected cube. Set $\pi_nu$ and $D^nu=(D_1^nu,\ldots,D_d^nu)$ equal to zero on the rest of $D$. We apply $\pi_n$ componentwise to vector-valued functions.

The vector $D^nu$ records differences of the vertex values. We will identify its weak limit by discrete integration by parts against functions supported in the interior of $D$. This avoids taking distributional derivatives across faces of the piecewise constant extension.

For an edge $e=\ol{xy}\in\sA'_n$ write $\Delta_eu=u(y)-u(x)$, choosing either orientation when only the square occurs. For edges in the positive coordinate directions we use $\Delta_{z,i}u=u(z+e_i/n)-u(z)$. Write
\[
 H_n(u):=n^{2-d}\sum_{e\in\sA'_n}(\Delta_eu)^2
\]
for the grid edge energy, with each edge counted once.

\begin{lem}\label{lem:compare}
Let $u$ be a function on $D_n$.
\begin{itemize}
\item[(a)] $\|\pi_nu\|_2^2\le 2d\,\|u\|_{2,n}^2$.
\item[(b)] $\|D^nu\|_2^2\le H_n(u)$.
If \assref{B1} holds then $H_n(u)\le c(d,M_0,\delta_0)\,\sE^n(u,u)$.
\item[(c)] Let $g\in C_b(D)$ and $g_n=g|_{D_n}$. Then $\pi_ng_n\to g$ in $L^2(D)$ and, whenever $\sup_n\|u_n\|_{2,n}<\infty$,
\[
 (u_n,g_n)_n-\int_D(\pi_nu_n)g\,dx\longrightarrow0 .
\]
In particular, $m_n\to m$ weakly on $\ol D$ and $\|g_n\|_{2,n}\to\|g\|_2$.
\end{itemize}
\end{lem}
\begin{proof}
(a) Each selected cell has volume $n^{-d}$ and $m_n(z)\ge n^{-d}/(2d)$, so
\[
 \|\pi_nu\|_2^2=n^{-d}\sum_{z\in D'_n}u(z)^2\le 2d\,\|u\|_{2,n}^2 .
\]

(b) By \eqref{eq:forward},
\[
 \|D^nu\|_2^2=n^{2-d}\sum_{z\in D'_n}\sum_{i=1}^d(\Delta_{z,i}u)^2\le H_n(u).
\]
Indeed, a positively oriented edge has a unique base point and direction, so it occurs at most once in this sum. Some edges near the boundary may be absent. To control all the edges under \assref{B1}, fix $e=\ol{xy}$ and choose the sequence $x_1=x,\ldots,x_N=y$ in \assref{B1}. Telescoping along this sequence and applying Cauchy--Schwarz gives
$$(\Delta_eu)^2\le N\sum_l(u(x_{l+1})-u(x_l))^2\le\frac{N}{\delta_0}\sum_lC^n_{x_l,x_{l+1}}(u(x_{l+1})-u(x_l))^2$$
with $N\le(2M_0+1)^d$. A given ordered pair $(z,z')$ occurs in the sequences of at most $2d(2M_0+1)^d$ edges (those with $x\in B(z,M_0/n)$), and at most once in each sequence. Summing over $e$ gives the claim.

(c) By Lemma \ref{lem:grid}(a), each $x\in D$ eventually lies in a selected cell whose lower corner tends to $x$. Thus $\pi_ng_n(x)\to g(x)$ by continuity inside $D$. Since $|\pi_ng_n|\le\|g\|_\infty$ and $D$ has finite measure, dominated convergence gives $\pi_ng_n\to g$ in $L^2(D)$.

To compare the pairings, first replace $g$ in the integral by $\pi_ng_n$. By (a), the error is at most $\sqrt{2d}\,\|u_n\|_{2,n}\|\pi_ng_n-g\|_2$, which tends to zero. The resulting integral is
\[
 \int_D(\pi_nu_n)(\pi_ng_n)\,dx=n^{-d}\sum_{z\in D'_n}u_n(z)g(z).
\]
Outside $\Lambda_n$ every vertex belongs to $D'_n$ and has mass $n^{-d}$. On $\Lambda_n$ the two weights differ by at most $n^{-d}$. Hence Cauchy--Schwarz and $n^{-d}\le 2d\,m_n(z)$ give
\begin{align*}
 \left|(u_n,g_n)_n-\int_D(\pi_nu_n)(\pi_ng_n)\,dx\right|
 &\le \|g\|_\infty n^{-d}\sum_{z\in\Lambda_n}|u_n(z)|\\
 &\le \sqrt{2d}\,\|u_n\|_{2,n}\|g\|_\infty
       (n^{-d}\card\Lambda_n)^{1/2}.
\end{align*}
This tends to zero by Lemma \ref{lem:grid}(b).

Taking $u_n\equiv1$ and using $\pi_n1\to1$ in $L^2(D)$ gives $\int g\,dm_n\to\int_Dg\,dx$ for every $g\in C_b(D)$. Restricting to $C(\ol D)$ gives weak convergence of the measures, and applying the integral convergence to $g^2$ gives the norm limit.
\end{proof}

The following notions are those of \cite{kuwae2003convergence} specialized to our setting; they replace the usual convergence of Hilbert space elements when the Hilbert spaces change with $n$. Following \cite{kuwae2003convergence}, we say that functions $u_n$ on $D_n$ converge \emph{strongly} to $u\in L^2(D,m)$ if there are $\tilde u_k\in C(\ol D)$ with $\tilde u_k\to u$ in $L^2(D)$ and $\lim_{k\to\infty}\limsup_{n\to\infty}\|u_n-\tilde u_k|_{D_n}\|_{2,n}=0$, and that $u_n$ converge \emph{weakly} to $u$ if $\sup_n\|u_n\|_{2,n}<\infty$ and $(u_n,g|_{D_n})_n\to(u,g)$ for every $g\in C(\ol D)$. (Since $\|g|_{D_n}\|_{2,n}\to\|g\|_2$ by Lemma \ref{lem:compare}(c), these are the notions of \cite[\S2.2]{kuwae2003convergence} for the convergence $L^2(D_n,m_n)\to L^2(D,m)$ with core $C(\ol D)$.)

\begin{lem}\label{lem:KS}
Let $u_n$ be functions on $D_n$ and $u\in L^2(D)$.
\begin{itemize}
\item[(a)] If $\sup_n\|u_n\|_{2,n}<\infty$, then $u_n\to u$ weakly on the varying spaces if and only if $\pi_nu_n\lto u$ weakly in $L^2(D)$.
\item[(b)] If $u_n\to u$ weakly then $\liminf_n\|u_n\|_{2,n}\ge\|u\|_2$; if moreover $\limsup_n\|u_n\|_{2,n}\le\|u\|_2$ then $u_n\to u$ strongly. Strong convergence implies weak convergence, and if $u_n\to u$ strongly and $v_n\to v$ weakly then $(u_n,v_n)_n\to(u,v)$.
\item[(c)] If $u_n\to u$ strongly and $g\in C(\ol D)$ then $g|_{D_n}\cdot u_n\to gu$ strongly. If $u_n\to u$ strongly and $G^n_\lambda (\tilde w|_{D_n})\to G_\lambda\tilde w$ strongly for every $\tilde w\in C(\ol D)$, where $G^n_\lambda$, $G_\lambda$ are bounded operators on $L^2(D_n,m_n)$, resp.\ $L^2(D)$, with norms at most $1/\lambda$, then $G^n_\lambda u_n\to G_\lambda u$ strongly.
\end{itemize}
\end{lem}
\begin{proof}
(a) By Lemma \ref{lem:compare}(c), $(u_n,g|_{D_n})_n$ and $\int_Dg\,\pi_nu_n\,dx$ differ by $o(1)$ for each $g\in C(\ol D)$. Since $\pi_nu_n$ is bounded in $L^2(D)$ by part (a) of that lemma, density of $C(\ol D)$ in $L^2(D)$ gives the equivalence.

(b) Suppose $u_n\to u$ weakly. For each $g\in C(\ol D)$, Cauchy--Schwarz and Lemma \ref{lem:compare}(c) give
\[
 |(u,g)|=\lim_n |(u_n,g|_{D_n})_n|
 \le \|g\|_2\liminf_n\|u_n\|_{2,n}.
\]
By density of $C(\ol D)$ in $L^2(D)$,
\[
 \|u\|_2=\sup_{\substack{g\in C(\ol D)\\g\ne0}}
 \frac{|(u,g)|}{\|g\|_2}\le\liminf_n\|u_n\|_{2,n}.
\]
If also $\limsup_n\|u_n\|_{2,n}\le\|u\|_2$, choose $\tilde u_k\in C(\ol D)$ converging to $u$ in $L^2(D)$. Expanding the square and using weak convergence for each fixed $k$ gives
\[
 \limsup_n\|u_n-\tilde u_k|_{D_n}\|_{2,n}^2
 \le \|u\|_2^2-2(u,\tilde u_k)+\|\tilde u_k\|_2^2
 =\|u-\tilde u_k\|_2^2 .
\]
Letting $k\to\infty$ proves strong convergence.

Conversely, if $u_n\to u$ strongly, take $\tilde u_k$ as in the definition of strong convergence. The triangle inequality and Lemma \ref{lem:compare}(c) give $\sup_n\|u_n\|_{2,n}<\infty$. For any $v_n\to v$ weakly,
\[
 |(u_n,v_n)_n-(\tilde u_k|_{D_n},v_n)_n|
 \le \|u_n-\tilde u_k|_{D_n}\|_{2,n}\sup_l\|v_l\|_{2,l}.
\]
For fixed $k$ the second pairing converges to $(\tilde u_k,v)$. Taking the limit superior in $n$ and then letting $k\to\infty$ yields $(u_n,v_n)_n\to(u,v)$. Taking $v_n=g|_{D_n}$ for $g\in C(\ol D)$ gives weak convergence of $u_n$, since $g|_{D_n}\to g$ weakly by Lemma \ref{lem:compare}(c).

(c) $\|g|_{D_n}\,u_n-(g\tilde u_k)|_{D_n}\|_{2,n}\le\|g\|_\infty\|u_n-\tilde u_k|_{D_n}\|_{2,n}$ gives the first claim. For the second, $\|G^n_\lambda u_n-G^n_\lambda (\tilde u_k|_{D_n})\|_{2,n}\le\lambda^{-1}\|u_n-\tilde u_k|_{D_n}\|_{2,n}$, $G^n_\lambda (\tilde u_k|_{D_n})\to G_\lambda\tilde u_k$ strongly, and $\|G_\lambda\tilde u_k-G_\lambda u\|_2\le\lambda^{-1}\|\tilde u_k-u\|_2$; a diagonal choice of the approximating functions in $C(\ol D)$ gives the claim.
\end{proof}

\begin{lem}\label{lem:W12}
Let $u_n$ be functions on $D_n$ such that
$$\sup_n\|u_n\|_{2,n}<\infty\qquad\text{and}\qquad\sup_n H_n(u_n)<\infty .$$
Then every subsequence has a further subsequence $(n')$ and a function $u\in W^{1,2}(D)$ such that
\[
 \pi_{n'}u_{n'}\lto u\quad\text{in }L^2(D),\qquad
 D^{n'}u_{n'}\lto\nabla u\quad\text{in }L^2(D)^d .
\]
\end{lem}
\begin{proof}
By Lemma \ref{lem:compare}(a),(b), the sequences $\pi_nu_n$ and $D^nu_n$ are bounded in the corresponding $L^2$ spaces. Passing to a common subsequence, still denoted by $n$, we may assume that they converge weakly to $u$ and $v=(v_1,\ldots,v_d)$, respectively. We show that $v_i$ is the distributional derivative $\partial_i u$.

Fix $\psi\in C_c^\infty(D)$ and extend $\psi$ and $\pi_nu_n$ by zero to $\bR^d$. Choose a compact neighborhood of $\operatorname{supp}\psi$ contained in $D$. By Lemma \ref{lem:grid}(a), for large $n$ all cubes meeting this neighborhood are selected. In particular, for almost every $x$ in the support of $\psi$, both the cell containing $x$ and its translate by $e_i/n$ are selected. Thus on this support
\[
 D_i^nu_n(x)=n\big(\pi_nu_n(x+e_i/n)-\pi_nu_n(x)\big).
\]
This is the only region where we need the identity. Changing variables in the first term now gives
\begin{align*}
 \int_D D_i^nu_n(x)\psi(x)\,dx
 &=\int_{\bR^d} n\big(\pi_nu_n(x+e_i/n)-\pi_nu_n(x)\big)\psi(x)\,dx\\
 &=-\int_D\pi_nu_n(x)\,n\big(\psi(x)-\psi(x-e_i/n)\big)\,dx .
\end{align*}
The backward difference of $\psi$ converges uniformly, hence strongly in $L^2(D)$, to $\partial_i\psi$. Taking limits gives $\int_D v_i\psi\,dx=-\int_D u\,\partial_i\psi\,dx$. Since each $v_i\in L^2(D)$, this identifies $v$ with $\nabla u$ and proves that $u\in W^{1,2}(D)$.
\end{proof}

\subsection{The key comparison}\label{sub:key}

We now compare the forms in the interior of $D$. Following \cite[Lemma 6.3]{bass2008symmetric}, we group the jumps by the edges of their canonical paths. A cutoff at the starting vertex allows us to do this without imposing any condition on paths near $\partial D$. The notation $K^n$ below lets us use the same result for the full conductances, their truncations and the local part of a chain with jumps.

\begin{prop}\label{prop:key}
Let $K^n$ be conductances on $D_n$ satisfying \assref{B2}. Suppose $K^n_{x,y}=0$ for $|x-y|>r_n$, where $r_n\to0$, and let $A_K^{(n)}$ be the matrix defined by \eqref{eq4.1} with $K^n$ in place of $C^n$. Suppose $A_K^{(n)}\to A$ uniformly on compact subsets of $D$. Let $u_n$ be functions on $D_n$ such that
\[
 \sup_n H_n(u_n)<\infty,\qquad D^nu_n\lto\nabla u\quad\text{in }L^2(D)^d
\]
for some $u\in W^{1,2}(D)$. Then for each $\chi\in C_c(D)$ and $g\in C^1(D)$,
\begin{equation}\label{eq:keyclaim}
 n^{2-d}\sum_{x,y\in D_n}\chi(x)\Delta u_n\,\Delta g\,K^n_{x,y}
 \longrightarrow \int_D\chi\,\nabla u\cdot A\nabla g\,dx ,
\end{equation}
where $\Delta u_n=u_n(y)-u_n(x)$ and $\Delta g=g(y)-g(x)$.
\end{prop}

\begin{proof}
Denote the sum on the left of \eqref{eq:keyclaim}, including its scaling factor, by $I_n$. Put $F=\chi\nabla g$ and extend $F$ by zero outside $D$. Our aim is to write $I_n$ as a pairing of the forward differences of $u_n$ with the vector field $A_K^{(n)}F$, up to an error tending to zero.

\emph{Step 1 (localization and linearization).}
Choose $a>0$ so that the closed $a$-neighborhood $L$ of $\operatorname{supp}\chi$ is contained in $D$. Take $n$ large enough that $2r_n<a$ and Lemma \ref{lem:grid}(a) applies to $L$. Consider an ordered pair $(x,y)$ with $K^n_{x,y}>0$ whose canonical path meets $\operatorname{supp}\chi$. The path and the segment $\ol{xy}$ both lie in the coordinate box with opposite corners $x,y$. The diameter of this box is $|y-x|\le r_n$, so the box lies in $L$. In particular, all edges of the path belong to $\sA'_n$ and their base points belong to $D'_n$.

Let $z$ be the base point of any such edge. The fundamental theorem of calculus gives
\[
 \chi(x)\Delta g-F(z)\cdot(y-x)
 =\int_0^1\big[\chi(x)\nabla g(x+t(y-x))-\chi(z)\nabla g(z)\big]\cdot(y-x)\,dt .
\]
All the arguments of $\chi$ and $\nabla g$ in this expression are within $r_n$ of $z$. Uniform continuity on $L$ therefore yields
\begin{equation}\label{eq:edge-error}
 \big|\chi(x)\Delta g-F(z)\cdot(y-x)\big|\le\eta_n|y-x|,\qquad \eta_n\to0,
\end{equation}
uniformly over the pairs and edges in question. If a path misses $\operatorname{supp}\chi$, then $\chi(x)=0$ and $F$ vanishes at every base point on the path. Such paths contribute nothing to either expression.

\emph{Step 2 (grouping by edges).}
Along each path considered in Step 1 we have the exact identity
\[
 \Delta u_n=\sum_{i=1}^d\ \sum_{z:\,(x,y)\in L_z^i}
 \sgn((y-x)_i)\,\Delta_{z,i}u_n .
\]
Insert this identity into $I_n$. In the summand corresponding to the edge based at $z$, replace $\chi(x)\Delta g$ by $F(z)\cdot(y-x)$. Denote the resulting sum by $J_n$. After interchanging the sums, the coefficient of $\Delta_{z,i}u_n$ in $J_n$ is
\begin{align*}
 &n^{2-d}\sum_{(x,y)\in L_z^i}
 K^n_{x,y}\,\sgn((y-x)_i)\,F(z)\cdot(y-x)\\
 &\qquad=n^{1-d}\sum_{j=1}^d F_j(z)
 \sum_{(x,y)\in L_z^i} K^n_{x,y}\,n(y-x)_j\,\sgn((y-x)_i)\\
 &\qquad=n^{1-d}\big(A_K^{(n)}(z)F(z)\big)_i .
\end{align*}
The full sum over $L_z^i$ appears here because every path through $z$ meets $\operatorname{supp}\chi$ whenever $F(z)\ne0$. Since $n\Delta_{z,i}u_n=D_i^nu_n(z)$ for $z\in D'_n$, we obtain
\begin{align}
 J_n&=n^{-d}\sum_{z\in D'_n}D^nu_n(z)\cdot A_K^{(n)}(z)F(z)\notag\\
 &=\int_D D^nu_n\cdot A_K^{(n)}\,\pi_n(F|_{D_n})\,dx .\label{eq:edge-pairing}
\end{align}
The last equality uses only that the three factors are constant on each selected cell of volume $n^{-d}$.

\emph{Step 3 (error estimate and passage to the limit).}
To sum the errors in \eqref{eq:edge-error}, fix an edge in direction $e_i$ based at $z$. For a given displacement $k=y-x$, at most $n|k_i|$ ordered pairs with that displacement use the edge. Thus \assref{B2} and the count in \eqref{eq:abound} give
\[
 \sum_{(x,y)\in L_z^i} n|y-x|K^n_{x,y}
 \le \sum_{k\in n^{-1}\bZ^d\setminus\{0\}} n^2|k|^2\varphi_0(n|k|)\le c .
\]
In particular the bound is independent of the number of edges in a path. Summing \eqref{eq:edge-error} with the weights from Step 2 and using Cauchy--Schwarz gives
\begin{align*}
 |I_n-J_n|
 &\le c\eta_n n^{1-d}\sum_{e\in\sA'_n}|\Delta_eu_n|\\
 &\le c\eta_n\big(n^{-d}\card\sA'_n\big)^{1/2}H_n(u_n)^{1/2}\longrightarrow0 ,
\end{align*}
since $\card\sA'_n\le d\,\card D_n$ and $n^{-d}\card D_n\le 2^d m(D)$.

Finally, $\pi_n(F|_{D_n})$ converges uniformly to $F$. Indeed, all cells meeting its limiting support are eventually selected, and the oscillation of $F$ on a cell tends uniformly to zero. The sampled fields vanish outside $L$ for large $n$. The local uniform convergence of the matrices now gives
\[
 A_K^{(n)}\,\pi_n(F|_{D_n})\longrightarrow AF\quad\text{strongly in }L^2(D)^d .
\]
Pairing this with $D^nu_n\lto\nabla u$ in \eqref{eq:edge-pairing} proves \eqref{eq:keyclaim}.
\end{proof}
\subsection{From resolvents to processes}\label{sub:scheme}

For $f\in L^2(D_n,m_n)$ let $P^n_tf(x):=\bE_x[f(X^n_t)]$ and $G^n_\lambda f:=\int_0^\infty e^{-\lambda t}P^n_tf\,dt$ be the transition semigroup and the resolvent of $X^n$; then $\|G^n_\lambda f\|_{2,n}\le\lambda^{-1}\|f\|_{2,n}$ and
\begin{equation}\label{eq:resolvent-id}
\sE^n(G^n_\lambda f,g)=(f,g)_n-\lambda(G^n_\lambda f,g)_n,\qquad f,g\in L^2(D_n,m_n).
\end{equation}

\begin{prop}\label{prop:scheme}
Let $(\mathcal Q,W^{1,2}(D))$ be a symmetric Dirichlet form on $L^2(D,m)$ with domain $W^{1,2}(D)$ such that $\mathcal Q_1^{1/2}$ is equivalent to the $W^{1,2}(D)$-norm, let $(T_t)$ and $(G_\lambda)$ be its semigroup and resolvent, let $\mathcal C\subset W^{1,2}(D)$ be a dense subset consisting of bounded functions continuous on $D$, and let $(X,\bP_m)$ be a process with c\`adl\`ag paths in $\ol D$ whose finite dimensional distributions satisfy \eqref{eq:fdd}. Suppose that
\begin{itemize}
\item[(i)] $\{\bP^n_{m_n}\}$ is tight in $\bD([0,\infty),\ol D)$;
\item[(ii)] for every $f\in C(\ol D)$ and $\lambda>0$, every subsequence of $u_n:=G^n_\lambda(f|_{D_n})$ has a further subsequence $(n')$ and a function $u\in W^{1,2}(D)$ such that
\[
 \pi_{n'}u_{n'}\lto u\quad\text{in }L^2(D),\qquad
 \lim_{n'}\sE^{n'}(u_{n'},g|_{D_{n'}})=\mathcal Q(u,g)
 \quad\text{for every }g\in\mathcal C .
\]
\end{itemize}
Then $G^n_\lambda (f|_{D_n})\to G_\lambda f$ strongly for every $f\in C(\ol D)$, and $\{X^n,\bP^n_{m_n}\}$ converges weakly to $\{X,\bP_m\}$ on $\bD([0,\infty),\ol D)$.
\end{prop}

\begin{proof}
\emph{Step 1 (identification of the weak limit).}
Fix $f\in C(\ol D)$ and $\lambda>0$. Write $f_n=f|_{D_n}$ and $u_n=G_\lambda^n f_n$. We have
\[
 \|u_n\|_{2,n}\le\lambda^{-1}\|f_n\|_{2,n}
 \le\lambda^{-1}\|f\|_\infty m_n(D_n)^{1/2},
\]
so the norms are uniformly bounded. Take a further subsequence $(n')$ as in (ii). By Lemma \ref{lem:KS}(a), $u_{n'}$ converges weakly to $u$ on the varying spaces.

For $g\in\mathcal C$, put $g_n=g|_{D_n}$. The discrete resolvent equation reads
\[
 \sE^n(u_n,g_n)+\lambda(u_n,g_n)_n=(f_n,g_n)_n .
\]
Along $(n')$, the first term converges to $\mathcal Q(u,g)$ by (ii). For the other terms, Lemma \ref{lem:compare}(c) allows us to replace both discrete pairings by integrals against $g$, even when $g$ has no continuous extension to the boundary. Since $\pi_{n'}u_{n'}\lto u$ weakly and $\pi_nf_n\to f$ strongly in $L^2(D)$, we obtain
\[
 \mathcal Q(u,g)+\lambda(u,g)=(f,g),\qquad g\in\mathcal C .
\]
The two sides are continuous in the Sobolev norm of $g$. By density the identity holds on $W^{1,2}(D)$, so $u=G_\lambda f$. Every subsequence has a further subsequence with this same weak limit. Hence the entire sequence converges weakly to $G_\lambda f$.

\emph{Step 2 (strong convergence).}
It remains to show that the norms converge. We use the fact that Step 1 gives weak convergence for every positive resolvent parameter. Fix $\lambda>0$, write $f_n=f|_{D_n}$ and set
\[
 u_\alpha^n=G_\alpha^n f_n,\qquad u_\alpha=G_\alpha f,\qquad \alpha>0 .
\]
For $h>0$ the resolvent identity gives
\begin{equation}\label{eq:two-parameters}
 u_\lambda^n-u_{\lambda+h}^n=hG_\lambda^n u_{\lambda+h}^n .
\end{equation}
Taking the inner product with $f_n$ and using self-adjointness of $G_\lambda^n$ yields
\[
 \frac1h(f_n,u_\lambda^n-u_{\lambda+h}^n)_n
 =(G_\lambda^n f_n,u_{\lambda+h}^n)_n
 =(u_\lambda^n,u_{\lambda+h}^n)_n .
\]
The expression on the left pairs the unknown functions with a fixed test function restricted to the grid. Thus for each fixed $h>0$, Step 1 applied at $\lambda$ and $\lambda+h$ gives
\begin{equation}\label{eq:cross-resolvent}
 (u_\lambda^n,u_{\lambda+h}^n)_n
 \longrightarrow \frac1h(f,u_\lambda-u_{\lambda+h})
 =(u_\lambda,u_{\lambda+h}),
\end{equation}
where the last equality follows from the same identity for the limiting resolvent.

To recover the squared norms from these inner products, we need an estimate uniform in $n$. By \eqref{eq:two-parameters} and the resolvent norm bound,
\[
 \|u_\lambda^n-u_{\lambda+h}^n\|_{2,n}
 \le\frac h\lambda\|u_{\lambda+h}^n\|_{2,n}
 \le\frac{h}{\lambda(\lambda+h)}\|f_n\|_{2,n}.
\]
Consequently,
\begin{align*}
 \big|\|u_\lambda^n\|_{2,n}^2-(u_\lambda^n,u_{\lambda+h}^n)_n\big|
 &\le\|u_\lambda^n\|_{2,n}\,\|u_\lambda^n-u_{\lambda+h}^n\|_{2,n}\\
 &\le h\lambda^{-3}\|f_n\|_{2,n}^2 .
\end{align*}
The analogous estimate holds in $L^2(D,m)$. Combining both estimates with \eqref{eq:cross-resolvent} gives
\[
 \limsup_{n\to\infty}\big|\|u_\lambda^n\|_{2,n}^2-\|u_\lambda\|_2^2\big|
 \le h\lambda^{-3}\big(\sup_n\|f_n\|_{2,n}^2+\|f\|_2^2\big).
\]
The supremum is finite by Lemma \ref{lem:compare}(c). Letting $h\downarrow0$ proves convergence of the norms. Together with Step 1 this yields strong convergence by Lemma \ref{lem:KS}(b).

\emph{Step 3 (semigroups and finite-dimensional distributions).}
By Step 2 and Lemma \ref{lem:KS}(c), whenever $h_n\to h$ strongly, we have $G^n_\lambda h_n\to G_\lambda h$ strongly for every $\lambda>0$. The equivalence of strong resolvent and semigroup convergence on varying Hilbert spaces \cite[Theorem 2.4]{kuwae2003convergence} therefore gives
\[
 P_t^n h_n\longrightarrow T_t h\quad\text{strongly for every }t>0.
\]

Fix $0=t_0<t_1<\cdots<t_k$ and $f_0,\ldots,f_k\in C(\ol D)$. Write $f_{j,n}=f_j|_{D_n}$ for $0\le j\le k$ and $s_j=t_j-t_{j-1}$ for $j\ge1$. To evaluate the iterated semigroups from the inside out, set $v_k^n=f_{k,n}$ and $v_k=f_k$, and for $j=k-1,\ldots,0$ put
\[
 v_j^n=f_{j,n}\,P^n_{s_{j+1}}v_{j+1}^n,\qquad
 v_j=f_j\,T_{s_{j+1}}v_{j+1}.
\]
By Lemma \ref{lem:compare}(c) and Lemma \ref{lem:KS}(b), $v_k^n\to v_k$ strongly. If $v_{j+1}^n\to v_{j+1}$ strongly, the semigroup convergence above gives strong convergence of the second factors, and multiplication by $f_{j,n}$ preserves it by Lemma \ref{lem:KS}(c). Thus $v_0^n\to v_0$ strongly. Pairing with the constant function $1$ and using Lemma \ref{lem:KS}(b), we obtain
\[
 \bE^n_{m_n}\Big[\prod_{j=0}^k f_j(X^n_{t_j})\Big]
 =(1,v_0^n)_n\longrightarrow (1,v_0)
 =\bE_m\Big[\prod_{j=0}^k f_j(X_{t_j})\Big].
\]
The first equality uses the Markov property of $X^n$, and the last follows from \eqref{eq:fdd}.

Finally, let $\bQ$ be any subsequential limit given by tightness in (i), and let $Y$ be the coordinate process under $\bQ$. Outside the countable set of fixed discontinuity times of $Y$, weak convergence along the subsequence gives the same limit with $Y$ in place of $X$ \cite[Theorem 3.7.8]{ethier2009markov}. Evaluation at time zero is always continuous. Approximating each positive time from above by times outside this set, we obtain equality of the product expectations at all times by right continuity and bounded convergence. These products determine the finite-dimensional distributions, which in turn determine the law on $\bD([0,\infty),\ol D)$. Thus $\bQ=\bP_m$, and tightness gives convergence of the whole sequence.
\end{proof}

\begin{rem}\label{rem:mosco}
The strong resolvent convergence established in the proof of Proposition \ref{prop:scheme} is also equivalent to Mosco convergence of $\sE^n$ to $\mathcal Q$ on the varying Hilbert spaces \cite[Theorem 2.4]{kuwae2003convergence}. Thus we obtain Mosco convergence by testing the mixed forms $\sE^n(u_n,g|_{D_n})$ in (ii).
\end{rem}

\section{\texorpdfstring{Truncation and the proof under \assref{A1}}{Truncation and the proof under (A1)}}\label{Section 5}

We first reduce both cases of Theorem \ref{thm2.1} to the comparison of forms with jumps of vanishing length. The choice of cutoff matters in case (ii), where our test functions are bounded but need not be Lipschitz.

\begin{lem}[Truncation for bounded test functions]\label{lem:truncate}
Suppose $C^n$ satisfies \assref{B2}. There are $r_n\to0$ with $nr_n\to\infty$ such that the conductances
\[
 K^n_{x,y}=C^n_{x,y}\mathbf 1_{\{|x-y|\le r_n\}}
\]
satisfy $\|A_K^{(n)}-A^{(n)}\|_\infty\to0$. Moreover, if $\sup_n\sE^n(u_n,u_n)<\infty$ and $\sup_n\|g_n\|_\infty<\infty$, then
\begin{equation}\label{eq:truncate}
 \sE^n(u_n,g_n)-n^{2-d}\sum_{x,y\in D_n}\Delta u_n\,\Delta g_n\,K^n_{x,y}
 \longrightarrow0 .
\end{equation}
\end{lem}
\begin{proof}
We choose $r_n$ slowly enough that the second moment tail absorbs the factor $r_n^{-2}$ needed to bound the total rate of discarded jumps. With $\tau$ as in \eqref{eq:tau}, set
\[
 r_n=\max\{n^{-1/2},\tau(\sqrt n)^{1/4}\}.
\]
Then $r_n\to0$, $nr_n\ge\sqrt n$ and $\tau(nr_n)\le\tau(\sqrt n)\le r_n^4$. The matrix estimate follows from \eqref{eq:normbound} with $R=nr_n$. For the discarded pairs, the tail estimate in Lemma \ref{lem:bounds} gives
\[
 \sup_{x\in D_n}\sum_{y:\,|x-y|>r_n} n^2 C^n_{x,y}
 \le c_d r_n^{-2}\tau(nr_n)\le c_d r_n^2 .
\]
Since $|\Delta g_n|\le 2\|g_n\|_\infty$, their contribution to the energy of $g_n$ is at most
\[
 4c_d\|g_n\|_\infty^2\,n^{-d}\card D_n\,r_n^2\longrightarrow0,
\]
where $n^{-d}\card D_n$ is bounded because $D$ is bounded. Cauchy--Schwarz on the discarded pairs now gives \eqref{eq:truncate}.
\end{proof}

\emph{Compactness for the full chain.}
In both main theorems we use the resolvent of $C^n$ throughout. For $f\in C(\ol D)$ and $\lambda>0$ put $f_n=f|_{D_n}$ and $u_n=G^n_\lambda f_n$. The resolvent bound and \eqref{eq:resolvent-id} give
\begin{align}
 \|u_n\|_{2,n}&\le\lambda^{-1}\|f_n\|_{2,n},\notag\\
 \sE^n(u_n,u_n)+\lambda\|u_n\|_{2,n}^2
 &=(f_n,u_n)_n\le\lambda^{-1}\|f_n\|_{2,n}^2 .\label{eq:res-bounds}
\end{align}
Since $\sup_n\|f_n\|_{2,n}<\infty$, the energies are bounded by some $\Lambda<\infty$. Condition \assref{B1} and Lemma \ref{lem:compare}(b) give a uniform bound on $H_n(u_n)$. By Lemma \ref{lem:W12}, every subsequence has a further subsequence along which
\begin{equation}\label{eq:weak-pair}
 \pi_nu_n\lto u,\qquad D^nu_n\lto\nabla u
\end{equation}
for some $u\in W^{1,2}(D)$. We keep the index $n$ along this subsequence. In particular, we need \assref{B1} only for the full chain, even when we use $K^n$ to compare the forms.

\subsection*{\texorpdfstring{Proof of Theorem \ref{thm2.1} under \assref{A1}}{Proof under (A1)}}
By Lemma \ref{lem:bounds}, \assref{M} holds, so Theorem \ref{thm3.1} gives tightness. We apply Proposition \ref{prop:scheme} with $\mathcal Q=\sE$ and $\mathcal C=C_b^1(\ol D)$, dense by \assref{A1}. In view of \eqref{eq:weak-pair}, it remains to prove that for each $g\in\mathcal C$,
\begin{equation}\label{eq:main-diff}
 \sE^n(u_n,g|_{D_n})\longrightarrow \sE(u,g).
\end{equation}
Let $K^n$ be as in Lemma \ref{lem:truncate}. It inherits \assref{B2} from $C^n$ and satisfies \assref{C1} by the matrix estimate. By \eqref{eq:truncate} we may replace $C^n$ by $K^n$ on the left of \eqref{eq:main-diff}. For $0\le\chi\le1$ in $C_c(D)$, Proposition \ref{prop:key} gives
\[
 I_n(\chi):=n^{2-d}\sum_{x,y\in D_n}\chi(x)\Delta u_n\,\Delta g\,K^n_{x,y}
 \longrightarrow\int_D\chi\,\nabla u\cdot A\nabla g\,dx .
\]
We must remove the weight $\chi$ on both sides. Let $L_g$ be a Lipschitz constant of a $C_b^1(\bR^d)$ extension of $g$. By Cauchy--Schwarz, $K^n\le C^n$ and $|\Delta g|\le L_g|y-x|$,
\begin{align*}
 &\big|I_n(1)-I_n(\chi)\big|\\
 &\quad\le \Lambda^{1/2}L_g
 \bigg(n^{-d}\sum_{x\in D_n}(1-\chi(x))^2
             \sum_y n^2|y-x|^2 C^n_{x,y}\bigg)^{1/2}\\
 &\quad\le (2dc_0\Lambda)^{1/2}L_g
       \|(1-\chi)|_{D_n}\|_{2,n} .
\end{align*}
Here we used \assref{M} and $n^{-d}\le 2d\,m_n(x)$. Since $\chi$ extends continuously by zero to $\ol D$, the last norm converges to $\|1-\chi\|_2$ by Lemma \ref{lem:compare}(c). On the continuous side,
\[
 \left|\int_D(1-\chi)\nabla u\cdot A\nabla g\,dx\right|
 \le \|A\|_\infty\|\nabla u\|_2L_g\|1-\chi\|_2 .
\]
Choose cutoffs equal to one on successively larger compact subsets exhausting $D$. For each fixed cutoff take the limit superior in $n$, and then let $\|1-\chi\|_2$ tend to zero. This gives the convergence of $I_n(1)$ to $\sE(u,g)$. Restoring the discarded pairs by \eqref{eq:truncate} gives \eqref{eq:main-diff}, completing the proof by Proposition \ref{prop:scheme}. \qed

\section{\texorpdfstring{Boundary estimates and the proof under \assref{B3}}{Boundary estimates and the proof under (B3)}}\label{Section 6}
When \assref{A1} fails, the restrictions of $C_b^1(\bR^d)$ functions need not be dense in $W^{1,2}(D)$. We use the variable-radius smoothing of \cite[Theorem 2.1]{BC13}. We give the details for mesh $1/n$ because we need both a boundary estimate and the exact limit of the grid edge energy. The latter will give a bound on the jump form in \S\ref{Section 7} with a constant independent of the test function.

Write $\delta_D(x)=\dist(x,\partial D)$ and $U_a=\{x\in D:\delta_D(x)<a\}$. Recall that $H_n$ counts each unoriented grid edge once.

\begin{lem}\label{lem:BC13}
There is a countable family $\{\varphi_j\}_{j\ge1}$ of bounded functions in $W^{1,2}(D)\cap C^\infty(D)$ which is dense in $W^{1,2}(D)$ and separates points of $D$. For each $g$ in this family, writing $g_n=g|_{D_n}$, we have
\begin{align}
 \lim_{a\downarrow0}\limsup_{n\to\infty}
 n^{2-d}\sum_{\substack{e\in\sA'_n\\e\subset U_a}}(\Delta_e g_n)^2&=0,
 \label{eq:edge-layer}\\
 \lim_{n\to\infty}H_n(g_n)&=\int_D|\nabla g|^2\,dx .\label{eq6.1}
\end{align}
\end{lem}
\begin{proof}
\emph{Step 1 (smoothing in the interior).}
For $s=2^{-k}$, $k\ge1$, choose a smooth regularized distance $r=r_s$ on $D$ such that
\[
 c(\delta_D(x)\wedge s)\le r(x)\le\delta_D(x)\wedge s,\qquad
 |\nabla r(x)|\le C ,
\]
with positive constants independent of $s$ (see \cite[proof of Theorem 2.1, Step 2]{BC13}, scaling the regularized distance by a fixed constant if necessary). Fix a nonnegative radial $\psi\in C_c^\infty(B(0,1/2))$ with integral one. For bounded $v\in W^{1,2}(D)$ put
\begin{equation}\label{eq5.3}
 g(x)=S_s v(x):=\int_{B(0,1/2)}\psi(z)v(x-r(x)z)\,dz .
\end{equation}
Since $r(x)\le\delta_D(x)$, every point $x-r(x)z$ in this integral lies in $D$. The kernel $r(x)^{-d}\psi((x-y)/r(x))$ shows that $g$ is smooth in $D$, and $\|g\|_\infty\le\|v\|_\infty$. We claim that
\begin{equation}\label{eq:smooth-grad}
 |\nabla g(x)|^2\le C r(x)^{-d}
       \int_{B(x,r(x)/2)}|\nabla v(y)|^2\,dy .
\end{equation}
For smooth $v$, differentiate \eqref{eq5.3}. The derivative of $x\mapsto x-r(x)z$ has norm at most $1+|\nabla r(x)|/2$ on the support of $\psi$. Jensen's inequality followed by the change of variables $y=x-r(x)z$ gives \eqref{eq:smooth-grad}. For general $v$, approximate it in $W^{1,2}$ on an interior neighborhood of the closed ball. For fixed $x$, the derivative on the left passes to the limit by the smooth kernel formula.

Whenever $|x-y|\le r(x)/2$, we have $\delta_D(x)/2\le\delta_D(y)\le 3\delta_D(x)/2$. Thus $r(y)$ and $r(x)$ are comparable, and $|x-y|\le C r(y)$. Integrating \eqref{eq:smooth-grad} and interchanging the integrals, we find that the coefficient of $|\nabla v(y)|^2$ is at most $C r(y)^{-d}m(B(y,Cr(y))\cap D)\le C'$. In particular,
\[
 \|\nabla S_s v\|_2\le C\|\nabla v\|_2
\]
uniformly in $s$.

\emph{Step 2 (grid edges near the boundary).}
Fix $s$ and write $h=1/n$. For $h\le s$ and any collection $F\subset\sA'_n$, integration along each edge and Cauchy--Schwarz give
\[
 h^{d-2}\sum_{e\in F}(\Delta_e g_n)^2
 \le h^{d-1}\sum_{e\in F}\int_e|\nabla g(x)|^2\,d\ell(x),
\]
where $d\ell$ denotes length. Substituting \eqref{eq:smooth-grad} and using the Tonelli theorem bounds the right hand side by $C\int_D|\nabla v(y)|^2 W_F(y)\,dy$, where
\[
 W_F(y)=h^{d-1}\sum_{e\in F}\int_e r(x)^{-d}
       \mathbf 1_{\{|x-y|\le r(x)/2\}}\,d\ell(x).
\]
For fixed $y$, only points $x\in B(y,Cr(y))$ contribute. Every selected edge lies at distance greater than $c_*h$ from $\partial D$. Since $s\ge h$, the lower bound on $r(x)$ and the comparability in Step 1 imply $r(y)\ge c'h$ whenever $W_F(y)>0$.

At most $C(1+r(y)/h)^d$ lattice edges meet this ball. Indeed, each has an endpoint in the ball of radius $Cr(y)+h$ about $y$, and each lattice vertex has at most $2d$ incident edges. Each edge has length $h$. Thus, whenever $W_F(y)>0$, we obtain
\[
 W_F(y)\le C h^d r(y)^{-d}\left(1+\frac{r(y)}h\right)^d
 = C\left(1+\frac h{r(y)}\right)^d
 \le C\left(1+\frac1{c'}\right)^d .
\]
The last inequality uses $r(y)\ge c'h$. Hence $W_F$ is uniformly bounded on $D$, independently of $n$, $s$ and $F$.
If $F$ consists of the edges contained in $U_a$, then $\delta_D(y)<3a/2$ wherever $W_F(y)>0$. We have proved
\[
 n^{2-d}\sum_{\substack{e\in\sA'_n\\e\subset U_a}}(\Delta_e g_n)^2
 \le C\int_{U_{3a/2}}|\nabla v|^2\,dy,\qquad 1/n\le s .
\]
The integral tends to zero with $a$, proving \eqref{eq:edge-layer}. This argument uses no nesting of the grids.

\emph{Step 3 (the exact energy limit).}
For $0\le\chi\le1$ in $C_c(D)$, sum over positively oriented edges with starting vertex $z$ and set
\[
 H_n^\chi(g_n)=n^{-d}\sum_{i=1}^d
 \sum_{z:\,\ol{z\,(z+e_i/n)}\in\sA'_n}
 \chi(z)\big(n\Delta_{z,i}g_n\big)^2 .
\]
By Lemma \ref{lem:grid}(a), for large $n$ every lattice point in the support of $\chi$ has all its forward edges in the grid. The difference quotients converge uniformly there to the corresponding partial derivatives. Riemann sums therefore give
\[
 \lim_n H_n^\chi(g_n)=\int_D\chi|\nabla g|^2\,dx .
\]
Choose $\chi=\chi_a$ equal to one on $D\setminus U_a$. If $\chi_a(z)\ne1$ and $1/n<a$, the entire edge starting at $z$ lies in $U_{2a}$. Hence
\[
 0\le H_n(g_n)-H_n^{\chi_a}(g_n)
 \le n^{2-d}\sum_{\substack{e\in\sA'_n\\e\subset U_{2a}}}(\Delta_e g_n)^2 .
\]
First let $n\to\infty$ for fixed $a$, then let $a\downarrow0$. By \eqref{eq:edge-layer} and dominated convergence the difference between the full discrete and continuous energies tends to zero. Counting only positive orientations gives the factor one in \eqref{eq6.1}.

\emph{Step 4 (density).}
For bounded $v\in W^{1,2}(D)$, Lebesgue differentiation gives $S_s v\to v$ almost everywhere as $s\downarrow0$, and bounded convergence gives convergence in $L^2(D)$. By Step 1 the sequence is bounded in $W^{1,2}(D)$, so it has a subsequence converging weakly in that space to $v$. The norm closure of the linear span of all the $S_s v$ is weakly closed. It therefore contains every bounded Sobolev function and, by truncation, all of $W^{1,2}(D)$.

The boundary estimate \eqref{eq:edge-layer} is preserved under finite linear combinations by Cauchy--Schwarz. Step 3 then gives \eqref{eq6.1} for these combinations as well. By separability choose a countable dense subset of the span. We may adjoin the coordinate functions to separate points. Indeed, since $D$ is bounded, they belong to the span because the radial symmetry of $\psi$ gives $S_s v=v$ for affine $v$.
\end{proof}

We give a path estimate in a form that also applies to the local part of the conductances in \S\ref{Section 7}. It is important that the bound depend on a weighted sum of the conductances, since the number of edges in a path may grow with $n$.

\begin{lem}\label{lem:paths}
Let $K^n$ satisfy \assref{B3} and vanish for $|x-y|>r_n$, with $r_n\le\rho_0$ for all sufficiently large $n$. Extend $K^n$ by zero outside $D_n\times D_n$ and put
\[
 L_n(K)=\sum_{k\in\Gamma_n}n^2|k|^2\sup_{x\in D_n}K^n_{x,x+k}.
\]
For every $B\subset D_n$, every $j$ and all sufficiently large $n$,
\begin{equation}\label{eq:pathbound}
 n^{2-d}\sum_{x\in B}\sum_{y\in D_n}(\Delta\varphi_j)^2 K^n_{x,y}
 \le\sqrt d\,L_n(K)\,n^{2-d}
 \sum_{\substack{e\in\sA'_n\\ e\subset B^{(r_n)}}}(\Delta_e\varphi_j)^2 ,
\end{equation}
where $B^{(r)}$ is the closed $r$-neighborhood of $B$. Under \assref{B2}, $\sup_n L_n(K)<\infty$.
\end{lem}
\begin{proof}
For $x\in B$ and $K^n_{x,y}>0$, write $k=y-x$. By \assref{B3} the canonical path from $x$ to $y$ uses grid edges. The path lies in the coordinate box with opposite corners $x,y$, so each of its edges lies in $B^{(r_n)}$. Telescoping along its at most $\sqrt d\,n|k|$ edges gives
\[
 (\varphi_j(y)-\varphi_j(x))^2
 \le\sqrt d\,n|k|\sum_{e\in\mathrm{path}(x,y)}(\Delta_e\varphi_j)^2 .
\]
For fixed $k$, a given edge parallel to $e_i$ occurs in at most $n|k_i|$ such paths. After multiplying by $K^n_{x,y}$ and summing over starting vertices, the coefficient of the squared increment along this edge is therefore at most
\[
 \sqrt d\,n|k|\,n|k_i|\sup_x K^n_{x,x+k}
 \le\sqrt d\,n^2|k|^2\sup_x K^n_{x,x+k}.
\]
Summing over $k$ gives \eqref{eq:pathbound}. Under \assref{B2}, the lattice count in \eqref{eq:M} bounds $L_n(K)$ by $\sum_{k\in\Gamma_n}n^2|k|^2\varphi_0(n|k|)\le c_3$.
\end{proof}

We now remove the interior cutoff. The following lemma applies both to the truncated conductances of \S\ref{Section 5} and to the local part of the chains in \S\ref{Section 7}.

\begin{lem}\label{lem:boundary-mixed}
Let $K^n\le C^n$ be conductances satisfying \assref{B3} and the assumptions on $K^n$ in Proposition \ref{prop:key}. Suppose $u_n$ and $u$ satisfy the hypotheses of that proposition and $\sE^n(u_n,u_n)\le\Lambda$ for all $n$. Then for every $\varphi_j$ from Lemma \ref{lem:BC13},
\begin{equation}\label{eq5.12}
 n^{2-d}\sum_{x,y\in D_n}\Delta u_n\,\Delta\varphi_j\,K^n_{x,y}
 \longrightarrow\int_D\nabla u\cdot A\nabla\varphi_j\,dx .
\end{equation}
\end{lem}
\begin{proof}
Fix $\epsilon>0$. By \eqref{eq:edge-layer} and the integrability of $|\nabla\varphi_j|^2$, choose $a>0$ so small that
\[
 \limsup_n n^{2-d}\sum_{\substack{e\in\sA'_n\\e\subset U_{2a}}}
   (\Delta_e\varphi_j)^2<\epsilon,\qquad
 \int_{U_a}|\nabla\varphi_j|^2\,dx<\epsilon .
\]
Choose $0\le\chi\le1$ in $C_c(D)$ equal to one on $D\setminus U_a$. Proposition \ref{prop:key} with $g=\varphi_j$ proves \eqref{eq5.12} with the weights $\chi(x)$ in the sum and $\chi$ in the integral. Only interior smoothness of $\varphi_j$ is used at this step.

To remove the weight, let $B_n=\{x\in D_n:\chi(x)\ne1\}$. Since $B_n\subset U_a$ and $r_n<a$ for large $n$, all grid edges in $B_n^{(r_n)}$ lie in $U_{2a}$. By Cauchy--Schwarz, $K^n\le C^n$ and Lemma \ref{lem:paths},
\begin{align*}
 &\left|n^{2-d}\sum_{x,y\in D_n}(1-\chi(x))\Delta u_n\,\Delta\varphi_j\,K^n_{x,y}\right|^2\\
 &\quad\le\Lambda\, n^{2-d}\sum_{x\in B_n}\sum_y(\Delta\varphi_j)^2K^n_{x,y}\\
 &\quad\le c\Lambda\,n^{2-d}\sum_{\substack{e\in\sA'_n\\e\subset U_{2a}}}(\Delta_e\varphi_j)^2 .
\end{align*}
The limit superior of the last expression is at most $c\Lambda\epsilon$ by our choice of $a$. On the integral side, Cauchy--Schwarz gives
\[
 \left|\int_D(1-\chi)\nabla u\cdot A\nabla\varphi_j\,dx\right|
 \le\|A\|_\infty\|\nabla u\|_2
 \left(\int_{U_a}|\nabla\varphi_j|^2\,dx\right)^{1/2}
 \le\|A\|_\infty\|\nabla u\|_2\epsilon^{1/2}.
\]
Since $\epsilon$ is arbitrary, these two bounds prove \eqref{eq5.12}.
\end{proof}

\subsection*{\texorpdfstring{Proof of Theorem \ref{thm2.1} under \assref{B3}}{Proof under (B3)}}
As in \S\ref{Section 5}, \assref{B2} implies \assref{M}, so Theorem \ref{thm3.1} gives tightness. For Proposition \ref{prop:scheme} take $\mathcal Q=\sE$ and $\mathcal C=\{\varphi_j\}_{j\ge1}$ from Lemma \ref{lem:BC13}. From any subsequence of the full resolvents, extract a further subsequence satisfying \eqref{eq:res-bounds} and \eqref{eq:weak-pair}.

Take $K^n$ from Lemma \ref{lem:truncate}. It inherits \assref{B2} and \assref{B3}, and its effective matrices converge locally uniformly to $A$ by \assref{C1} and the lemma. In particular, $r_n\le\rho_0$ eventually, so all retained jumps are covered by the path condition. Lemma \ref{lem:boundary-mixed} gives \eqref{eq5.12} for every $j$. Since each $\varphi_j$ is bounded, \eqref{eq:truncate} restores the discarded pairs and yields
\[
 \sE^n(u_n,\varphi_j|_{D_n})\longrightarrow\sE(u,\varphi_j).
\]
This verifies (ii) of Proposition \ref{prop:scheme} and completes the proof. \qed

\section{Discrete Approximation of Reflected Diffusions with Jumps on General Bounded Domains}\label{Section 7}

We first show that the assumptions on the discrete jumps ensure that the limiting jump energy is finite on the whole Sobolev space. We use only \assref{B3} and the two conditions on the jump kernels in \assref{C2}.

\begin{lem}\label{lem:jump-bound}
Suppose that $C^n$ satisfies \assref{B3} and that \assref{C2}\assref{C2ii},\assref{C2iii} hold. For every integer $N\ge1$ such that $1/N\le\rho_0$ and every $f\in W^{1,2}(D)$,
\begin{equation}\label{eq:small-limit}
 \iint_{\substack{x,y\in D\\0<|x-y|<1/N}}
 (f(x)-f(y))^2j(x,y)\,dx\,dy
 \le \sqrt d\,\kappa(N)\int_D|\nabla f|^2\,dx .
\end{equation}
In particular, \eqref{eq:jump-bound} holds.
\end{lem}

\begin{proof}
\emph{Step 1 (small jumps on the grid).}
Take $g$ in the family of Lemma \ref{lem:BC13} and write $g_n=g|_{D_n}$. For $N\ge\max\{1,1/\rho_0\}$, with $1/\infty=0$, put
\[
 K^n_{x,y}=C_J^n(x,y)\mathbf 1_{\{|x-y|<1/N\}} .
\]
Condition \assref{B3} passes to these conductances, and \assref{C2}\assref{C2ii} gives
\[
 L_n(K)\le n^{-d}\sum_{k\in\Gamma_n,\,|k|<1/N}|k|^2\phi(|k|)\le\kappa(N).
\]
Taking $B=D_n$ and $r_n=1/N$ in \eqref{eq:pathbound} therefore yields
\begin{equation}\label{eq:smalljump}
 n^{2-d}\sum_{x\in D_n}\sum_{y:\,|x-y|<1/N}
 (\Delta g)^2 C^n_J(x,y)
 \le\sqrt d\,\kappa(N)\,H_n(g_n).
\end{equation}
The right hand side has limit $\sqrt d\,\kappa(N)\|\nabla g\|_2^2$ by \eqref{eq6.1}. The coefficient of the squared gradient norm is independent of $g$.

\emph{Step 2 (passage to the limiting kernel).}
For $x\in Q_n(z)$ with $z\in D'_n$ write $z_n(x)=z$. Define
\[
 J^n_{<}(x,y)=J^n(x,y)
 \mathbf 1_{\{0<|z_n(x)-z_n(y)|<1/N\}}
\]
when both cells are selected and put $J^n_{<}=0$ elsewhere. The cutoff is imposed on the cell corners so that the integral below is a sum over precisely the selected pairs of corners. By \eqref{eq:Jn},
\begin{align*}
 &\iint_{D\times D}\big(\pi_ng_n(x)-\pi_ng_n(y)\big)^2 J^n_{<}(x,y)\,dx\,dy\\
 &\quad=n^{2-d}\sum_{\substack{z,z'\in D'_n\\0<|z-z'|<1/N}}
       \big(g(z)-g(z')\big)^2 C_J^n(z,z') .
\end{align*}
Since $D'_n\subset D_n$ and all terms are nonnegative, this is bounded by the left hand side of \eqref{eq:smalljump}.

By Lemma \ref{lem:grid}(a), each $x\in D$ eventually belongs to a selected cell, with $z_n(x)\to x$. Hence $\pi_ng_n(x)\to g(x)$. By \assref{C2}\assref{C2iii}, $J^n(x,y)\to j(x,y)$ almost everywhere off the diagonal. The cutoff indicators converge except possibly on the diagonal and the null set $|x-y|=1/N$. Fatou's lemma and Step 1 now give \eqref{eq:small-limit} for $g$.

\emph{Step 3 (extension to all Sobolev functions).}
Given $f\in W^{1,2}(D)$, choose $g_k$ from the dense family with $g_k\to f$ in $W^{1,2}(D)$. Passing to a subsequence, we also have $g_k(x)\to f(x)$ for almost every $x$. The squared increments then converge for almost every pair $(x,y)$. Applying Fatou's lemma once more and using $\|\nabla g_k\|_2\to\|\nabla f\|_2$ proves \eqref{eq:small-limit}.

Finally, fix one such $N$ large enough that $1/N<\operatorname{diam}D$. For $|x-y|\ge1/N$ and large $n$, the distance between the cell corners is at least $1/(2N)$ whenever both cells are selected. By \assref{C2}\assref{C2ii},\assref{C2iii}, $j(x,y)\le M_N$ almost everywhere on this region, where $M_N=\sup_{[1/(2N),\,1+\operatorname{diam}D]}\phi<\infty$. Thus
\[
 \iint_{\substack{x,y\in D\\|x-y|\ge1/N}}
 (f(x)-f(y))^2j(x,y)\,dx\,dy
 \le 4M_N m(D)\|f\|_2^2 .
\]
Adding this to \eqref{eq:small-limit} proves \eqref{eq:jump-bound}.
\end{proof}

\subsection*{\texorpdfstring{Proof of Theorem \ref{thm:jumps}}{Proof for the jump case}}
We apply Proposition \ref{prop:scheme} with $\mathcal Q=\sG$, $\mathcal C=\{\varphi_j\}_{j\ge1}$ and the process $Z$. Lemma \ref{lem:jump-bound} and \eqref{eq:ue} give the equivalence of the form norm and the Sobolev norm, as explained after \eqref{eq:jump-bound}. By Remark \ref{rem:jump-moments} the full conductances satisfy \assref{M}, so Theorem \ref{thm3.1} gives tightness.

For $f\in C(\ol D)$ and $\lambda>0$, put $u_n=G_\lambda^n(f|_{D_n})$. By \eqref{eq:res-bounds}, $\sE^n(u_n,u_n)\le\Lambda$ uniformly in $n$. Since \assref{B1} holds for $C^n$, from any subsequence we may extract a further subsequence $(n')$ satisfying \eqref{eq:weak-pair}. To verify (ii) it suffices to prove, for each $j$,
\begin{equation}\label{eq:jumpconv}
\lim_{n'}\sE^{n'}_J(u_{n'},\varphi_j|_{D_{n'}})=\sG_J(u,\varphi_j),\qquad \lim_{n'}\sE^{n'}_C(u_{n'},\varphi_j|_{D_{n'}})=\sG_C(u,\varphi_j).
\end{equation}

\emph{The jump part.} Fix an integer $N\ge1$ with $1/N\le\rho_0$. Split $\sE^n_J(u_n,\varphi_j|_{D_n})=\Sigma^n_{<1/N}+\Sigma^n_{\ge1/N}$ according to $|x-y|<1/N$ or $|x-y|\ge1/N$. By Cauchy--Schwarz, \eqref{eq:smalljump} with $g=\varphi_j$, and \eqref{eq6.1},
\[
 \limsup_n|\Sigma^n_{<1/N}|
 \le\Lambda^{1/2}\big(\sqrt d\,\kappa(N)\big)^{1/2}\|\nabla\varphi_j\|_2
 \longrightarrow0\qquad(N\to\infty).
\]
For the limiting integral, Cauchy--Schwarz and \eqref{eq:small-limit} applied to $u$ and $\varphi_j$ give
\begin{multline*}
 \left|\iint_{0<|x-y|<1/N}(u(x)-u(y))(\varphi_j(x)-\varphi_j(y))j(x,y)\,dx\,dy\right|\\
 \le\sqrt d\,\kappa(N)\|\nabla u\|_2\|\nabla\varphi_j\|_2\longrightarrow0
\end{multline*}
as $N\to\infty$. It therefore suffices to show, for fixed $N$,
\begin{equation}\label{eq:bigjumps}
\lim_{n'}\Sigma^{n'}_{\ge1/N}=\iint_{|x-y|\ge1/N}\big(u(x)-u(y)\big)\big(\varphi_j(x)-\varphi_j(y)\big)j(x,y)\,dx\,dy .
\end{equation}
As in Step 2 of Lemma \ref{lem:jump-bound}, we impose the cutoff on the lower corners of the selected cells. Set
\[
 J^n_{\ge}(x,y)=J^n(x,y)
 \mathbf 1_{\{|z_n(x)-z_n(y)|\ge1/N\}}
\]
when both cells are selected, and put $J^n_{\ge}=0$ elsewhere. Write $v_n=\pi_n(\varphi_j|_{D_n})$ and define
\[
 \Pi^n=\iint_{D\times D}
 \big(\pi_nu_n(x)-\pi_nu_n(y)\big)
 \big(v_n(x)-v_n(y)\big)J^n_{\ge}(x,y)\,dx\,dy .
\]
The integrand is constant on each product of selected cells. By \eqref{eq:Jn}, integrating over such a product gives exactly the corresponding term of $\Sigma^n_{\ge1/N}$, since $n^{-2d}n^{d+2}=n^{2-d}$.

Thus the only missing pairs have at least one endpoint in $D_n\setminus D'_n\subset\Lambda_n$. For each $z\in D_n$, condition \assref{M} gives
\[
 n^2\sum_{z':\,|z-z'|\ge1/N} C_J^n(z,z')
 \le N^2\sum_{z'}n^2|z-z'|^2 C^n_{z,z'}\le c_0N^2 .
\]
Counting either endpoint and applying Cauchy--Schwarz to the missing pairs, we obtain
\[
 \big|\Sigma^n_{\ge1/N}-\Pi^n\big|
 \le 2\|\varphi_j\|_\infty\Lambda^{1/2}
 \big(2c_0N^2 n^{-d}\card\Lambda_n\big)^{1/2}
 \longrightarrow0
\]
by Lemma \ref{lem:grid}(b).

It remains to pass to the limit in $\Pi^n$. By symmetry of $J^n_{\ge}$,
\[
 \Pi^n=2\int_D\pi_nu_n(x)w_n(x)\,dx,\qquad
 w_n(x)=\int_D\big(v_n(x)-v_n(y)\big)J^n_{\ge}(x,y)\,dy .
\]
For fixed $N$, \assref{C2}\assref{C2ii} bounds $J^n_{\ge}$ uniformly by the supremum of $\phi$ on $[1/N,\operatorname{diam}D+1]$. As in Lemma \ref{lem:jump-bound}, $z_n(x)\to x$ and $v_n(x)\to\varphi_j(x)$ for $x\in D$. Since the set $|x-y|=1/N$ has measure zero, \assref{C2}\assref{C2iii} gives
\[
 J^n_{\ge}(x,y)\longrightarrow j(x,y)\mathbf 1_{\{|x-y|\ge1/N\}}
 \quad\text{for almost every }(x,y)\in D\times D .
\]
Dominated convergence in $y$ therefore gives $w_n(x)\to w(x)$ for almost every $x$, where
\[
 w(x)=\int_D\big(\varphi_j(x)-\varphi_j(y)\big)
 j(x,y)\mathbf 1_{\{|x-y|\ge1/N\}}\,dy .
\]
Since $D$ has finite measure and the $w_n$ are uniformly bounded, dominated convergence gives $w_n\to w$ strongly in $L^2(D)$. By Lemma \ref{lem:KS}(a), $\pi_{n'}u_{n'}\lto u$ weakly in $L^2(D)$. In particular, $\|\pi_{n'}u_{n'}\|_2$ is bounded, so
\[
\left|\int_D \pi_{n'}u_{n'}(w_{n'}-w)\,dx\right|
\le \|\pi_{n'}u_{n'}\|_2\,\|w_{n'}-w\|_2\longrightarrow 0.
\]
Testing the weak convergence against $w$ now gives
\[
\Pi^{n'}=2\int_D\pi_{n'}u_{n'}(x)\,w_{n'}(x)\,dx
\longrightarrow 2\int_Du(x)w(x)\,dx.
\]
By symmetry of $j$, the last expression equals the right hand side of \eqref{eq:bigjumps}. Since $\Sigma^{n'}_{\ge1/N}-\Pi^{n'}\to0$, this proves \eqref{eq:bigjumps}.

\emph{The continuous part.} We apply Lemma \ref{lem:boundary-mixed} with $K^n=C_C^n$. To check its hypotheses, first note that $C_C^n\le C^n$ and $C_C^n$ vanishes for $|x-y|>\varepsilon_n$. Thus $r_n=\varepsilon_n\to0$, and for large $n$ all these jumps are covered by \assref{B3}. Next, \assref{B2} for $C_C^n$ gives the uniform bound on $L_n(K)$ needed in the boundary estimate. Finally, \assref{C2}\assref{C2i} is precisely the local uniform convergence of $A_C^{(n)}$ required in Proposition \ref{prop:key}.

The forward differences in \eqref{eq:weak-pair} are those of the resolvent of the full chain. Their energy bound uses \assref{B1} only for $C^n$. Consequently \eqref{eq5.12} yields
\[
 \lim_{n'}\sE_C^{n'}(u_{n'},\varphi_j|_{D_{n'}})
 =\int_D\nabla u\cdot A\nabla\varphi_j\,dx=\sG_C(u,\varphi_j).
\]
Adding the two limits in \eqref{eq:jumpconv} gives the mixed form limit for $\sG$. Proposition \ref{prop:scheme} now proves Theorem \ref{thm:jumps}.
\qed

\section{Construction of the Approximating Markov Chains}\label{sec:construction}
The theorems of \S\ref{Section 2} are convergence criteria for given conductances. In this section we construct conductances that satisfy them. Throughout this section, a \emph{diffusion matrix} is a symmetric $d\times d$ matrix-valued function $A=(a_{ij})$ on $D$ satisfying the continuity condition (a) and the uniform ellipticity condition (b) of \S\ref{Section 2}, with constant $\lambda_0$ in \eqref{eq:ue}. The construction for diffusions works for every diffusion matrix. For jumps we treat two classes of kernels for which the geometric condition \assref{B3} can also be verified. As before, $D$ is an arbitrary bounded domain.
 All constructions are for sufficiently large $n$, which is harmless since finitely many indices do not affect convergence.

A jump in direction $v$ contributes a multiple of $vv^{\mathsf T}$ to the limiting matrix. We first determine how to choose these multiples continuously when the available directions are fixed. We then show that a single finite range suffices for all matrices with the same ellipticity bounds.

We say that the conductances have range $R\ge1$ if $C^n_{x,y}=0$ whenever $|x-y|>R/n$, as in \assref{B5}. The corresponding cone is
\begin{equation}\label{eq:cone}
 \mathcal K_R:=\Big\{\sum_{v\in\bZ^d,\ 0<|v|\le R}c_v\,vv^{\mathsf T}: c_v\ge0\Big\}.
\end{equation}
It is a closed convex polyhedral cone of positive semidefinite matrices. Let $V_R$ contain one representative of each pair $\{v,-v\}$ of primitive integer vectors of length at most $R$, choosing $e_i$ in each coordinate direction. Here primitive means that the coordinates have greatest common divisor one. The vectors in $V_R$ generate the same cone, since $(kv)(kv)^{\mathsf T}=k^2vv^{\mathsf T}$.

\begin{lem}[Lattice decomposition]\label{lem:lattice-decomposition}
Let $A$ be a diffusion matrix.
\begin{itemize}
\item[(a)] If $A(x)-\delta I\in\mathcal K_R$ for every $x\in D$ and some fixed $\delta>0$, then there are bounded nonnegative continuous functions $\alpha_v$ on $D$ such that
\begin{equation}\label{eq:lattice-decomposition}
 A(x)=\sum_{v\in V_R}\alpha_v(x)vv^{\mathsf T},\qquad
 \alpha_{e_i}(x)\ge\delta\quad(1\le i\le d).
\end{equation}
At each $x$, at most $d(d+1)/2+d$ coefficients are nonzero.
\item[(b)] With $\delta=(2\lambda_0)^{-1}$ and $R=\sqrt d\,(\lambda_0+1)$, we have
\[
 H-\delta I\in\mathcal K_R\qquad
 \text{whenever }\lambda_0^{-1}I\le H\le\lambda_0 I .
\]
\end{itemize}
\end{lem}
\begin{proof}
(a) Intersect the cone with the hyperplane of matrices of trace one. The resulting polytope is
\[
 P=\operatorname{conv}\left\{\frac{vv^{\mathsf T}}{|v|^2}:v\in V_R\right\}.
\]
Indeed, if $M=\sum_v c_vvv^{\mathsf T}$ has trace one, then the numbers $c_v|v|^2$ are nonnegative and sum to one. The displayed points are distinct because collinear primitive vectors agree up to sign.

Fix a triangulation of $P$ using these points \cite[Proposition 2.2.4]{DRS}. On each simplex let $\lambda_v$ be the barycentric coordinate of $vv^{\mathsf T}/|v|^2$, setting it to zero if this point is not a vertex of the simplex. On a shared face the coordinates of vertices outside that face vanish, while the remaining coordinates are uniquely determined by the face. Thus the functions $\lambda_v$ agree across simplices and are continuous on $P$.

For $0\ne M\in\mathcal K_R$ put
\[
 \beta_v(M)=\frac{\operatorname{tr}M}{|v|^2}
 \lambda_v\left(\frac{M}{\operatorname{tr}M}\right),\qquad
 \beta_v(0)=0 .
\]
The barycentric identity gives $M=\sum_{v\in V_R}\beta_v(M)vv^{\mathsf T}$. The bound $0\le\beta_v(M)\le\operatorname{tr}M$ gives continuity at zero as well. By the dimension of the trace-one hyperplane, at most $d(d+1)/2$ coefficients are nonzero at any $M$.

Now apply this decomposition to $A(x)-\delta I$ and restore the reserved weight in the coordinate directions. Set
\[
 \alpha_v(x)=\beta_v(A(x)-\delta I)
       +\delta\,\mathbf 1_{\{v\in\{e_1,\ldots,e_d\}\}} .
\]
This gives \eqref{eq:lattice-decomposition} and adds at most $d$ nonzero coefficients. Taking traces in \eqref{eq:lattice-decomposition} gives $\alpha_v(x)|v|^2\le\operatorname{tr} A(x)\le d\lambda_0$, so the bound is uniform in $x$ and $v$.

(b) We use independent rounding as in \cite[\S3.4]{Tro15}, applied here to the columns of a matrix square root. We reserve an extra diagonal term to absorb the variances introduced by rounding. Put
\[
 B=H-\frac{3}{4\lambda_0}I,\qquad b_i=B^{1/2}e_i,\qquad t=\sqrt{d\lambda_0}.
\]
Then $B\ge(4\lambda_0)^{-1}I$, $B=\sum_{i=1}^d b_ib_i^{\mathsf T}$ and $|b_i|^2\le\lambda_0$.

Round each coordinate of $tb_i$ independently to obtain an integer vector $V_i$. Specifically, round $m+p$, with $m\in\bZ$ and $0\le p<1$, to $m+1$ with probability $p$ and to $m$ otherwise. The mean is unchanged and the variance is $p(1-p)\le1/4$. Independence makes the covariance matrix $D_i$ diagonal, so
\[
 \bE[V_iV_i^{\mathsf T}]=t^2b_ib_i^{\mathsf T}+D_i,\qquad
 0\le D_i\le\tfrac14 I .
\]
Every possible value of $V_i$ has length at most
 $
 t|b_i|+\sqrt d\le\sqrt d\,(\lambda_0+1)=R .
$
Thus each expectation is a finite convex combination of matrices in $\mathcal K_R$, with a possible zero vector contributing nothing. Finally,
\[
 H-\delta I
 =\frac1{t^2}\sum_{i=1}^d\bE[V_iV_i^{\mathsf T}]
 +\left(\frac1{4\lambda_0}I-\frac1{t^2}\sum_{i=1}^dD_i\right).
\]
The term in parentheses is diagonal and nonnegative because $d/(4t^2)=1/(4\lambda_0)$. It belongs to $\mathcal K_R$ by the coordinate generators $e_ie_i^{\mathsf T}$. This proves (b). The rounding is used only to prove cone membership. Part (a) supplies the continuous coefficients for the conductances.
\end{proof}

\begin{prop}\label{prop:construct-diffusion}
For every diffusion matrix $A$, there are conductances $C^{n,\mathrm{diff}}$ of range $\sqrt d\,(\lambda_0+1)$ satisfying \assref{B1}--\assref{B5} and \assref{C1}. Thus Theorem \ref{thm2.1} applies via \assref{B3} on every bounded domain.
\end{prop}
\begin{proof}
Choose $R$ and $\delta$ by Lemma \ref{lem:lattice-decomposition}(b). Part (a) then gives \eqref{eq:lattice-decomposition}. We describe the construction for any such decomposition, writing $V=V_R$. Call an unordered pair $\{x,y\}\subset D_n$ admissible if both canonical paths from $x$ to $y$ and from $y$ to $x$ use only edges of $\sA'_n$. Requiring both paths makes admissibility symmetric in $x$ and $y$. For $v\in V$ and $x,y=x+v/n\in D_n$ set
\begin{equation}\label{eq:construct-diffusion}
C^{n,\mathrm{diff}}_{x,y}=C^{n,\mathrm{diff}}_{y,x}
:=\frac{\alpha_v(x)+\alpha_v(y)}4
\mathbf 1_{\{\{x,y\}\text{ is admissible}\}},
\end{equation}
and set all remaining conductances to zero. No pair receives conflicting definitions, since $V$ has no opposite directions.

Every coordinate edge of $\sA'_n$ is admissible and has conductance at least $\delta/2$. Thus \assref{B1} holds with the direct path, $M_0=2$ and $\delta_0=\delta/2$, and the lower bound in \assref{B4} follows since every vertex belongs to a selected cube. Bounded coefficients and finitely many directions give the upper bound in \assref{B4}. Since $|v|\le R$ for every $v\in V$, \assref{B5} holds, and \assref{B2} follows with a bounded compactly supported nonincreasing envelope. Admissibility gives \assref{B3}, even with $\rho_0=\infty$.

To verify \assref{C1}, fix a compact set $K\subset D$ and a compact neighborhood $L$ of $K$ in $D$. Consider a cell meeting $K$ with lower corner $z$, and the edge from $z$ to $z+e_i/n$. For large $n$, every coordinate box of diameter at most $R/n$ containing $z$ lies in $L$. Lemma \ref{lem:grid}(a) then ensures that both canonical paths between the opposite corners of any such lattice box use only grid edges. In particular, the admissibility cutoff removes no contribution to \eqref{eq4.1} at $z$.

Fix $v\in V$. The canonical path with displacement $v/n$ has $|v_i|$ edges parallel to $e_i$. Each can be translated onto the given unoriented edge in exactly one way, giving $|v_i|$ distinct starting points. The same count applies to $-v/n$. For either displacement, the endpoints $x,y$ lie within $R/n$ of $z$. Uniform continuity on $L$ gives
\[
 C^{n,\mathrm{diff}}_{x,y}
 =\frac{\alpha_v(x)+\alpha_v(y)}4
 =\frac{\alpha_v(z)}2+o(1)
\]
uniformly over these pairs and cells. In \eqref{eq4.1} the weight is $v_j\sgn(v_i)$ for both orientations, since reversing the displacement changes both signs. Thus the two families together contribute
\[
 2|v_i|\left(\frac{\alpha_v(z)}2+o(1)\right)v_j\sgn(v_i)
 =\alpha_v(z)v_iv_j+o(1).
\]
This also holds for $v_i=0$, when neither family crosses the edge. Summing over $V$ gives $a^{(n)}_{ij}(z)=a_{ij}(z)+o(1)$ uniformly over cells meeting $K$. Since each such cell has diameter $\sqrt d/n$, uniform continuity of $A$ on $L$ gives \assref{C1} on $K$.

\end{proof}

\subsection*{\texorpdfstring{Bounds on the range of the conductances}{Bounds on the range of the conductances}}
Lemma \ref{lem:lattice-decomposition}(b) gives a uniform range for the entire ellipticity class. For a particular $A$, the cone in \eqref{eq:cone} lets us test whether a smaller range suffices.

\begin{prop}\label{prop:minrange}
Let $A$ be a diffusion matrix and let $R\ge1$.
\begin{itemize}
\item[(i)] Suppose that there is $\delta>0$ such that $A(x)-\delta I\in\mathcal K_R$ for all $x\in D$. Then there are conductances of range $R$ satisfying \assref{B1}--\assref{B5} and \assref{C1}.
\item[(ii)] Suppose that conductances of range $R$ satisfy the upper bound in \assref{B4} and \assref{C1}. Then $A(x)\in\mathcal K_R$ for every $x\in D$.
\end{itemize}
\end{prop}

\begin{proof}
(i) Apply Lemma \ref{lem:lattice-decomposition}(a) at the given range $R$. The resulting coefficients have the uniform coordinate lower bound $\delta$. Hence the construction \eqref{eq:construct-diffusion} and the verification in Proposition \ref{prop:construct-diffusion} apply with $V=V_R$. All jumps have length at most $R/n$.

(ii) \emph{Necessity of the cone condition.}
We recover the entries of $A$ by testing Proposition \ref{prop:key} against coordinate functions. Fix $\chi\in C_c(D)$ with $\chi\ge0$ and $\int_D\chi\,dx=1$. For $1\le i,j\le d$ take $u(x)=x_i$, $u_n=u|_{D_n}$ and $g(x)=x_j$.

We check the hypotheses of the proposition. The range bound and the upper bound in \assref{B4} give \assref{B2} with $\varphi_0(t)=c_2\mathbf 1_{\{t\le R\}}$. We may therefore take $K^n=C^n$ and $r_n=R/n$, with matrix convergence given by \assref{C1}. Only edges parallel to $e_i$ contribute to $H_n(u_n)$, and on each such edge the absolute increment is $1/n$. Hence
$
 H_n(u_n)\le n^{-d}\card D_n\le 2^d m(D).
$
Moreover, $D^nu_n=e_i$ on every selected cell and vanishes elsewhere. Thus $\|D^nu_n-e_i\|_2^2=m(D\setminus N_n)\to0$ by Lemma \ref{lem:grid}(b). This verifies the gradient hypothesis directly, without using \assref{B1}.

For each ordered pair write $v_{xy}=n(y-x)$. Since $\nabla u=e_i$ and $\nabla g=e_j$, \eqref{eq:keyclaim} gives
\[
 n^{-d}\sum_{x,y\in D_n}\chi(x)C^n_{x,y}(v_{xy})_i(v_{xy})_j
 \longrightarrow \int_D\chi(x)a_{ij}(x)\,dx .
\]
Combining these limits entry by entry yields
\[
 n^{-d}\sum_{x,y\in D_n}\chi(x)C^n_{x,y}v_{xy}v_{xy}^{\mathsf T}
 \longrightarrow \int_D\chi(x)A(x)\,dx .
\]
Every nonzero term on the left is a nonnegative multiple of a generator of $\mathcal K_R$, since $v_{xy}\in\bZ^d$ and $|v_{xy}|\le R$ whenever $C^n_{x,y}>0$. Closedness of the cone puts the integral in $\mathcal K_R$. Finally, given $x_*\in D$, choose such weights $\chi$ supported in balls about $x_*$ with radii tending to zero. By continuity the integrals converge to $A(x_*)$, proving the claim.
\end{proof}

The cone $\mathcal K_R$ can be identified explicitly for the two smallest ranges.

\begin{cor}\label{cor:minrange}
\begin{itemize}
\item[(a)] Let $A$ be a diffusion matrix. If $A(x)$ is diagonal for every $x\in D$, then there are nearest neighbor conductances, that is, conductances of range $1$, satisfying \assref{B1}--\assref{B5} and \assref{C1}. If $A(x)$ is not diagonal for some $x\in D$, then no conductances of range $1$ satisfy the upper bound in \assref{B4} and \assref{C1}.
\item[(b)] $\mathcal K_{\sqrt2}$ is the cone of symmetric matrices $M=(m_{ij})$ with $m_{ii}\ge\sum_{j\ne i}|m_{ij}|$ for all $i$. Consequently, for a diffusion matrix $A$, conductances of range $\sqrt2$ satisfying \assref{B1}--\assref{B5} and \assref{C1} exist if $A$ is uniformly strictly diagonally dominant, i.e.\ $a_{ii}(x)-\sum_{j\ne i}|a_{ij}(x)|\ge\delta'$ for some $\delta'>0$ and all $x\in D$ and $i$. If $A(x)$ is not diagonally dominant for some $x\in D$, then no conductances of range $\sqrt2$ satisfy the upper bound in \assref{B4} and \assref{C1}.
\end{itemize}
\end{cor}

\begin{proof}
(a) The only integer vectors with $0<|v|\le1$ are $\pm e_i$, so $\mathcal K_1$ consists of the nonnegative diagonal matrices. If $A(x)$ is diagonal for every $x\in D$, then $A(x)-\delta I\in\mathcal K_1$ for all $x\in D$ with $\delta=(2\lambda_0)^{-1}$ by \eqref{eq:ue}. Proposition \ref{prop:minrange}(i) and (ii) give the two assertions.

(b) The integer vectors with $0<|v|\le\sqrt2$ are $\pm e_i$ and $\pm e_i\pm e_j$, $i\ne j$. Each generator $vv^{\mathsf T}$ is diagonally dominant, and diagonal dominance is preserved under sums with nonnegative coefficients by the triangle inequality. Conversely, if $M$ is diagonally dominant, then
$$M=\sum_i\Big(m_{ii}-\sum_{j\ne i}|m_{ij}|\Big)e_ie_i^{\mathsf T}+\sum_{i<j}|m_{ij}|\,(e_i+\sigma_{ij}e_j)(e_i+\sigma_{ij}e_j)^{\mathsf T},\qquad\sigma_{ij}:=\sgn m_{ij},$$
with nonnegative coefficients. If $A$ is uniformly strictly diagonally dominant, then $A(x)-\delta I$ is diagonally dominant for $\delta=\delta'$. Proposition \ref{prop:minrange} gives the remaining assertions.
\end{proof}

For fixed $d$, let $R_{\mathrm{worst}}(d,\lambda_0)$ be the smallest range that suffices for every diffusion matrix satisfying \eqref{eq:ue} on every bounded domain, with conductances satisfying \assref{B1}--\assref{B5} and \assref{C1}. Such a range exists by Proposition \ref{prop:construct-diffusion}, since the available lattice directions change only at discrete lengths.

\begin{cor}\label{cor:worst-range}
For $d\ge2$ and $\lambda_0\ge2$,
\[
 \frac{\lambda_0}{4}\le R_{\mathrm{worst}}(d,\lambda_0)
 \le \sqrt d\,(\lambda_0+1).
\]
Thus the worst-case range has linear growth in $\lambda_0$ for each fixed $d\ge2$.
\end{cor}
\begin{proof}
The upper bound is Proposition \ref{prop:construct-diffusion}. For the lower bound set $\lambda=\lambda_0$ and consider the constant matrix
$
 H_\lambda=\begin{pmatrix}\lambda/2&1/2\\1/2&2/\lambda\end{pmatrix}.
$
Both $H_\lambda-\lambda^{-1}I$ and $\lambda I-H_\lambda$ have nonnegative diagonal entries. Their determinants are $1/4-\lambda^{-2}$ and $\lambda^2/2-5/4$, respectively, so \eqref{eq:ue} holds. In dimension $d>2$ take $A=H_\lambda\oplus I_{d-2}$, and in dimension two take $A=H_\lambda$.

By Proposition \ref{prop:minrange}(ii), any admissible range $R$ must satisfy $A\in\mathcal K_R$. For every integer vector $v$ of length at most $R$,
$
 |v_1v_2|\le R|v_2|\le Rv_2^2 .
$
Taking nonnegative linear combinations of the generators gives $|a_{12}|\le Ra_{22}$. Thus $1/2\le 2R/\lambda$, as claimed.
\end{proof}

\emph{An example with fixed eigendirections.}
The preceding matrices change orientation with $\lambda$. The required range can also diverge when the eigendirections are fixed. In dimension two, let $t_1:=(1+\sqrt5)/2$ and $t_2:=(1-\sqrt5)/2$ be the two roots of $t^2-t-1=0$, and consider the orthonormal vectors $\xi_1:=(1,t_1)/\sqrt{1+t_1^2}$ and $\xi_2:=(-t_1,1)/\sqrt{1+t_1^2}$. If $A(x_1)=\xi_1\xi_1^{\mathsf T}+\varepsilon\,\xi_2\xi_2^{\mathsf T}$ for some $x_1\in D$ and some $\varepsilon\in(0,1]$, then the range of any conductances as in Proposition \ref{prop:minrange}(ii) satisfies
\begin{equation}\label{eq:range-lower}
R\ge\big(9(1+t_1^2)\big)^{-1/4}\varepsilon^{-1/4}.
\end{equation}
To see this, let $v=(p,q)\in\bZ^2\setminus\{0\}$. The number $(q-pt_1)(q-pt_2)$ equals the nonzero integer $q^2-pq-p^2$. If $p\ne0$ and $|q-pt_1|\le1/2$, then $|q-pt_2|\le|q-pt_1|+\sqrt5|p|\le3|p|$, hence $|q-pt_1|\ge1/(3|p|)$. The same bound holds trivially if $|q-pt_1|>1/2$. Therefore $(v\cdot\xi_2)^2=(q-pt_1)^2/(1+t_1^2)\ge1/(9(1+t_1^2)|v|^2)$, and this also holds if $p=0$. By Proposition \ref{prop:minrange}(ii), $A(x_1)=\sum_{0<|v|\le R}c_vvv^{\mathsf T}$ with $c_v\ge0$. Hence
$$\varepsilon=\xi_2^{\mathsf T}A(x_1)\xi_2=\sum_vc_v(v\cdot\xi_2)^2\ge\frac{\sum_vc_v|v|^2}{9(1+t_1^2)R^4}=\frac{\operatorname{tr}A(x_1)}{9(1+t_1^2)R^4}\ge\frac1{9(1+t_1^2)R^4},$$
which is \eqref{eq:range-lower}. For this family the lower bound grows as the fourth root of the condition number of $A(x_1)$.

\begin{rem}[The case \texorpdfstring{$d=2$}{d=2}]\label{rem:mirebeau}
For $d=2$ the smallest range for a nonnegative rank-one decomposition of a single matrix is known precisely from the work of Mirebeau \cite{Mir16} on finite difference schemes for anisotropic diffusion that satisfy the discrete maximum principle; decompositions of this type go back to \cite{MW53}. Let $H$ be a positive definite $2\times2$ matrix and write $\|e\|_{H^{-1}}:=(e\cdot H^{-1}e)^{1/2}$. Let $V(H)$ be the set of strict $H^{-1}$-Voronoi vectors in the sense of \cite[Definition 11]{Mir16}. By \cite[Proposition 16]{Mir16}, $V(H)$ consists of the four or the six shortest vectors, with respect to $\|\cdot\|_{H^{-1}}$, among the integer vectors with coprime coordinates. By \cite[Theorem 12]{Mir16}, $H=\sum_{e\in V(H)}c_e\,ee^{\mathsf T}$ with $c_e\ge0$, and the convex hull of $V(H)$ is contained in the convex hull of the vectors of any other such decomposition of $H$. Consequently,
$$\min\{R:\ H\in\mathcal K_R\}=\max_{e\in V(H)}|e|=:R(H).$$
Let $\mu\ge1$ be such that $H$ has condition number $\mu^2$, and let $\theta$ be the angle between its eigenvectors and the coordinate axes. By \cite[Theorem 19]{Mir16}, there are absolute constants $0<c<C$ with the following properties. First, $R(H)\le C\mu$ for almost every $\theta$, and hence $H\in\mathcal K_{C\mu}$ for every $\theta$, because $\mathcal K_{C\mu}$ is closed. Second, the essential supremum of $R(H)$ over $\theta$ is at least $c\mu$. Third, the average of $R(H)$ over $\theta$ lies between $c\mu^{1/2}$ and $C\mu^{1/2}$. Thus the smallest range is of the order of the square root of the condition number in the worst case, and of the order of its fourth root on average over orientations. The lower bound in \eqref{eq:range-lower} has the same exponent as this average.

For $d=2$, Corollary \ref{cor:worst-range} gives the same worst-case order in $\lambda_0$ directly for the conductances. Its upper bound also reserves a uniform positive weight in each coordinate direction, as required by our construction.
\end{rem}

Proposition \ref{prop:minrange} gives two different tests for a prescribed range. For example, by Corollary \ref{cor:minrange}(b), the positive definite matrix
$
 H=\begin{pmatrix}1&1\\1&2\end{pmatrix}
$
belongs to $\mathcal K_{\sqrt2}$, but $H-\delta I$ fails diagonal dominance in its first row for every $\delta>0$. Thus membership in the cone alone does not give the uniform coordinate weights used in our construction. We denote the smallest range guaranteed by part (i) by
\begin{equation}\label{eq:RA}
R_A:=\min\big\{R\ge1:\ \exists\,\delta>0\ \text{such that } A(x)-\delta I\in\mathcal K_R
 \ \text{for all }x\in D\big\}.
\end{equation}
The set is nonempty by Lemma \ref{lem:lattice-decomposition}(b), and the minimum is attained because the cone changes only at lengths of lattice vectors. In Proposition \ref{prop:construct-jumps} we use range $R_A$ for the local part. By \eqref{eq:gen}, this part has jump rate of order $n^2$ at every vertex. The additional jump rate is bounded in case (a) and is at most of order $n^\alpha$ in case (b). Thus the local part accounts for most transitions, even though a jump kernel that is nonzero on a set of positive measure requires jumps of macroscopic length.

\begin{prop}\label{prop:construct-jumps}
Let $A$ be a diffusion matrix, and let $R_A$ be defined by \eqref{eq:RA}. Each of the following jump kernels admits conductances satisfying the hypotheses of Theorem \ref{thm:jumps}, whose local part $C^n_C$ has range $R_A$:
\begin{itemize}
\item[(a)] on an arbitrary bounded domain $D$, a bounded measurable symmetric kernel $j$ such that $j(x,y)=0$ for $|x-y|<r_*$, for some $r_*>0$;
\item[(b)] on an open rectangular box $D$ with sides parallel to the coordinate axes, a measurable symmetric kernel satisfying
$$0\le j(x,y)\le c_7|x-y|^{-d-\alpha},\qquad 0<\alpha<2.$$
\end{itemize}
\end{prop}
Case (b) includes kernels with infinitely many small jumps, such as $j(x,y)=|x-y|^{-d-\alpha}$. On an arbitrary bounded domain, we do not claim that every kernel satisfying \eqref{eq:jump-bound} admits such a construction.
\begin{proof}
Take the conductances of range $R_A$ from Proposition \ref{prop:minrange}(i) as $C_C^n$. Choose $R\ge R_A$ with $R>4\sqrt d$ and use the splitting scale $\varepsilon_n=R/n$. The cutoff for the jump part is
\[
 s_n=\begin{cases}
 r_*/2 &\text{in case (a)},\\
 R/n &\text{in case (b)} .
 \end{cases}
\]
For large $n$ we have $s_n\ge\varepsilon_n$ in both cases. Define
\begin{equation}\label{eq:construct-jumps}
 C_J^n(z,z')=
 \begin{cases}
 \displaystyle n^{d-2}\int_{Q_n(z)}\int_{Q_n(z')}j(x,y)\,dy\,dx
 & z,z'\in D'_n,\ |z-z'|>s_n,\\[4pt]
 0 &\text{otherwise}.
 \end{cases}
\end{equation}
This definition evaluates the integral only on retained pairs of cells. In particular, in case (b) it avoids integrating a singular kernel over adjacent cells. Symmetry follows from that of $j$. The local conductances vanish beyond $R_A/n\le\varepsilon_n$, and the jump conductances vanish up to $\varepsilon_n$. Thus the split of their sum in \S\ref{Section 2} recovers exactly $C_C^n$ and $C_J^n$.

To see the normalization, take $x\in Q_n(z)$ and $y\in Q_n(z')$ for a retained pair. By \eqref{eq:Jn},
\[
 J^n(x,y)=n^{d+2}C_J^n(z,z')
 =n^{2d}\int_{Q_n(z)}\int_{Q_n(z')}j(a,b)\,db\,da .
\]
This is the average of $j$ over the product of the two cells, whose volume is $n^{-2d}$. On all other pairs $J^n$ vanishes.
For (a), writing $c_7:=\|j\|_\infty$, we have $C_J^n(z,z')\le c_7n^{-d-2}$. For $\phi(t)=c_7$, the annulus estimate following \assref{C2} gives $\kappa(N)\le c\,c_7N^{-d-2}\to0$, verifying \assref{C2}\assref{C2ii}. Choose $\rho_0=r_*/2$. No jump of $C_J^n$ has length at most $\rho_0$, so \assref{B3} follows from the construction of the local part in Proposition \ref{prop:minrange}(i).

For (b), whenever $|z-z'|>R/n$, all $x\in Q_n(z)$ and $y\in Q_n(z')$ satisfy $|x-y|\ge|z-z'|/2$. Hence
$$C_J^n(z,z')\le 2^{d+\alpha}c_7 n^{-d-2}|z-z'|^{-d-\alpha}.$$
Condition \assref{C2}\assref{C2ii} follows with $\phi(t)=2^{d+\alpha}c_7 t^{-d-\alpha}$, for which $\kappa(N)\le c\,N^{\alpha-2}$. For sufficiently large $n$, the selected cubes form a Cartesian array, so changing coordinates successively between any two vertices stays within its edges. Thus \assref{B3} holds for all jumps of the Markov chain.

In both cases Proposition \ref{prop:minrange}(i) gives \assref{B2} and \assref{C2}\assref{C2i} for the local part. Its paths in \assref{B1} also work for the full conductances since $C^n\ge C_C^n$.

It remains to check \assref{C2}\assref{C2iii}. Fix an off-diagonal pair $(x,y)$ which is a Lebesgue point of $j$. Almost every such pair has this property since $j$ is locally integrable away from the diagonal. By Lemma \ref{lem:grid}(a), for all large $n$ the points lie in selected cells with lower corners $z_n,z'_n$ converging to $x,y$, respectively. Whenever these cells are retained, their product is a cube of side $1/n$ containing $(x,y)$. Its average converges to $j(x,y)$ by Lebesgue differentiation, since the cube lies in a ball centered at $(x,y)$ of comparable volume.

In case (b), $s_n\to0$, so the pair is eventually retained. In case (a), the pair is eventually retained if $|x-y|>r_*/2$. If $|x-y|<r_*/2$, it is eventually discarded and $j(x,y)=0$ by hypothesis. The threshold set $|x-y|=r_*/2$ has measure zero. This proves \assref{C2}\assref{C2iii} in both cases.
\end{proof}

\section*{Funding}
Xiaodan Li is supported by NSFC, China (No.\ 12301184).

\section*{Declaration of generative AI use}
This work was initiated during XL's visit to the University of Washington from 2018 to 2019 as a visiting Ph.D.\ student. After a complete draft of the manuscript had been prepared, we used Claude, an AI model developed by Anthropic, and GPT-6.3, developed by OpenAI, to proofread the text, polish the presentation and check our mathematical arguments. The authors have reviewed and verified all mathematical arguments and take full responsibility for the content of this paper.

\end{document}